\documentclass{amsart}

\usepackage{amssymb,amsfonts}
\usepackage{mathtools}
\usepackage{extarrows}
\usepackage{mathrsfs}
\usepackage{graphicx}
\usepackage{tikz}
\usepackage{tikz-cd}
\usepackage{hyperref}

\theoremstyle{plain}
\newtheorem{theorem}{Theorem}[section]

\newtheorem{corollary}[theorem]{Corollary}
\newtheorem{lemma}[theorem]{Lemma}
\newtheorem{proposition}[theorem]{Proposition}

\theoremstyle{definition}

\theoremstyle{remark}

\newtheorem{remark}[theorem]{Remark}

\begin{document}

\title[The Quiver associated to certain category of perverse sheaves]{The Quiver associated to certain category of perverse sheaves on $\operatorname{M}_n(\mathbb{C})$}

\author{Abhishek Dangodara}
\date{December 7, 2026}
\begin{abstract}
    Various categories of perverse sheaves often admit interpretations as categories of representations of a quiver, though explicit descriptions of these quivers are often difficult to obtain. A foundational description was established by Lőrincz and Walther in the context of certain $\mathcal{D}$-modules on the variety of $n\times n$ matrices, $M_{n}(\mathbb{C})$. Braden and Grinberg gave a perverse sheaf analogue for coefficients in $\mathbb{C}$. In this paper, we identify the quiver associated with the category of $G$-equivariant perverse sheaves on $M_{n}(\mathbb{C})$, with coefficients in a field $\Bbbk$ of any characteristic. The quiver is constructed by mapping the simple perverse objects $IC_{k}$ to the vertices and calculating the edges via the dimension of the first extension groups, $\operatorname{Ext}^{1}(IC_{k},IC_{l})$. We determine all the relations in the associated quiver inductively. As an application of this equivalence, we demonstrate how the Fourier-Deligne transform switches the $IC_{k}$'s and provide explicit descriptions of the indecomposable projective and injective objects.
\end{abstract}
\maketitle

\section{Introduction}
Many categories of perverse sheaves can be described as categories of representations of quivers with relations \cite{gelfand1996perverse, vilonen1994perverse}, although explicit descriptions are often difficult to obtain.

This article treats one of them. Let $\operatorname{X}_n := \operatorname{M}_n(\mathbb{C})$ be the variety of
$n \times n$ complex matrices and let $\operatorname{G}_n := \operatorname{GL}_n(\mathbb{C}) \times
\operatorname{GL}_n(\mathbb{C})$ act on $\operatorname{X}_n$ by $(g,h) \cdot x = g x h^{-1}$. The orbits of
this action are the sets $\operatorname{X}_n^k$ of matrices of corank $k$, for $0 \le k \le n$, which gives a stratification of the variety $\operatorname{X}_n$. Braden and Grinberg \cite{MR1666554} studied perverse sheaves with respect to this stratification with coefficients in $\mathbb{C}$. Later, and in a
different but parallel setting, L\H{o}rincz and Walther \cite{lőrincz2019categoriesequivariantdmodules} showed that
the category of $\operatorname{G}_n$-equivariant coherent $\mathcal{D}$-modules on $\operatorname{X}_n$ is
equivalent to the category of representations of the quiver $\widehat{AA_n}$: 
\[\begin{tikzcd}
	0 && 1 && 2 && \cdots && n
	\arrow["{u_0}", shift left, from=1-1, to=1-3]
	\arrow["{v_0}", shift left, from=1-3, to=1-1]
	\arrow["{u_1}", shift left, from=1-3, to=1-5]
	\arrow["{v_1}", shift left, from=1-5, to=1-3]
	\arrow["{u_2}", shift left, from=1-5, to=1-7]
	\arrow["{v_2}", shift left, from=1-7, to=1-5]
	\arrow["{u_{n-1}}", shift left, from=1-7, to=1-9]
	\arrow["{v_{n-1}}", shift left, from=1-9, to=1-7]
\end{tikzcd}\]
with the relations
\[
  u_i v_i = 0 = v_i u_i, \qquad 0 \leq i \leq n-1 .
\]

Let $\Bbbk$ be a field. Denote the category of $\operatorname{G}_n$-equivariant perverse sheaves on
$\operatorname{X}_n$ with coefficients in $\Bbbk$ by $\operatorname{Perv}_{\operatorname{G}_n}(\operatorname{X}_n, \Bbbk)$.
It is a natural question to ask whether the quiver description exists for $\operatorname{Perv}_{\operatorname{G}_n}(\operatorname{X}_n, \Bbbk)$. Cipriani and Woolf \cite{cipriani2019perverse} show the quiver description exists as long as there are finitely many strata and the category of local systems on each of them has enough projectives, which is true in our case. 

We show that there is a unique simple object associated to each stratum, which we denote by $\operatorname{IC}_k$ for $0\leq k\leq n$. Since the number of vertices is the number of simple objects, we get $n+1$ vertices of the quiver. The dimension of $\operatorname{Ext}^1$ groups between the simple objects gives us all the arrows. The relations between the arrows are not easy to obtain and usually need information about multiplicities of simples in projective covers. In our case, we will show how to get all the relations inductively. This gives the following main result:

\begin{theorem}\label{thm:main}
Let $\Bbbk$ be a field. For every $n \geq 1$ there is an equivalence of categories
  \[
    \operatorname{Perv}_{\operatorname{G}_n}(\operatorname{X}_n, \Bbbk) \cong \operatorname{rep}(\widehat{AA_n}, \Bbbk).
  \]
\end{theorem}
The Theorem \ref{thm:main} lets one transport structural facts about $\operatorname{rep}(\widehat{AA_n})$, where everything is computable by hand, back to the geometric side. 

\subsection{Applications}
The Fourier–Sato  transform $\mathbb{T}$ is a $t$-exact autoequivalence of the category
$\operatorname{Perv}_{\operatorname{G}_n}(\operatorname{X}_n, \Bbbk)$ that carries the constant sheaf $\operatorname{IC}_{0}$
to the skyscraper $\operatorname{IC}_n$. Its effect on the other simple objects is harder to compute in general. We will show how the uniseriality of the projective covers of $\operatorname{IC}_0$ and $\operatorname{IC}_n$ gives
\[
 \mathbb{T}(\operatorname{IC}_k) \cong \operatorname{IC}_{n-k}, \qquad 0 \le k \le n .
\]

Secondly, it's easier to construct the projective cover of simple objects from the quiver side. Thus, we can construct the projective cover of $\operatorname{IC}_k$ where each simple occurs exactly once. For $0\leq k \leq n$, we will show that the perverse sheaf
\[
 ^p\operatorname{H}^0(j_{0!}^kj_{0}^{k*} (\mathbb{T}({}^p\operatorname{H}^0(j_{n-k!}\Bbbk[\dim  \operatorname{X}_n^{n-k}]))))
\]
is the projective cover of $\operatorname{IC}_k$ in $\operatorname{Perv}_{\operatorname{G}_n}(\operatorname{X}_n, \Bbbk)$,
where $j_{k} : \operatorname{X}_n^k \xhookrightarrow{} \operatorname{X}_n$ and $j_0^k : \cup_{i=0}^k\operatorname{X}_n^i \xhookrightarrow{} \operatorname{X}_n$ are the inclusion maps.

\section{Preliminaries}
Let $\operatorname{X}_n:= \operatorname{M}_n(\mathbb{C})$ and $\operatorname{G}_n:= \operatorname{GL}_n(\mathbb{C})\times \operatorname{GL}_n(\mathbb{C})$ be the group acting on $\operatorname{X}_n$ by the following action 
$$(g,h)\cdot x = gxh^{-1}$$ for all $(g,h)\in \operatorname{G}_n$ and $x\in \operatorname{X}_n$. 
The orbits of this action are completely classified by the corank of the matrix.
This gives a stratification of $\operatorname{X}_n$ in terms of corank of matrices, i.e., $$\operatorname{X}_n=\bigsqcup_{0\leq k \leq n} \operatorname{X}_n^k$$ where $\operatorname{X}_n^k = \{x\in \operatorname{X}_n\ |\ \text{corank}(x) = k \}$.

\begin{proposition}\label{prop:closure dim}
For $0\leq k\leq n$, we have:
$$\overline{\operatorname{X}_n^k}=\bigsqcup_{l\geq k}\operatorname{X}_n^l$$
\end{proposition}

\begin{proof}
For $0\leq k\leq n$, let $$x_k=\begin{pmatrix} I_{n-k} & 0\\ 0 & 0\end{pmatrix}.$$ Let $l>k$. Any matrix $A\in \operatorname{X}_n^l$ is of the form $g\cdot x_l$ for some $g\in \operatorname{G}_n$.
Consider the map
\begin{align*}
	\varphi_g:\mathbb{C}&\to\operatorname{X}_n\\
    t &\mapsto g\cdot\begin{pmatrix} I_{n-l} & 0 & 0 \\ 0 & t\,I_{l-k} & 0\\ 0 & 0 & 0_k\end{pmatrix}.
\end{align*}

For $t\neq 0$, we have $\text{corank}(\varphi_g(t))=k$ i.e. $\varphi_g(t)\in\operatorname{X}_n^k$ and $\varphi_g(0)=A$.
Since $\varphi_g$ is continuous, $\varphi_g^{-1}\big(\overline{\operatorname{X}_n^k}\big)$ is closed in $\mathbb{C}$ and contains the dense subset $\mathbb{C}^\times$, hence $$\varphi_g^{-1}\big(\overline{\operatorname{X}_n^k}\big)=\mathbb{C}.$$
Thus, $A\in\overline{\operatorname{X}_n^k}$. Since $A$ was arbitrarily chosen, we get $\operatorname{X}_n^l\subset \overline{\operatorname{X}_n^k}$ for all $l>k$. 
Clearly, $\operatorname{X}_n^k\subset \overline{\operatorname{X}_n^k}$ and we get 
$$\bigsqcup_{l\geq k}\operatorname{X}_n^l \subset \overline{\operatorname{X}_n^k}.$$
Since $\bigsqcup_{l\geq k}\operatorname{X}_n^l$ is a Zariski closed variety defined by the vanishing of $(n-k+1) \times (n-k+1)$ minors in $\operatorname{X}_n$, we get our result.
\end{proof}

\begin{lemma}\label{stab connected}
The stabilizer of any matrix $x\in \operatorname{X}_n$ is connected.	
\end{lemma}
\begin{proof}	
The stabilizer of $x\in \operatorname{X}_n$ is the subgroup:
$$\operatorname{Stab}(x) = \{ (g,h) \in \operatorname{G}_n \mid gx = xh \} $$

Suppose the matrix $x$ has corank $r$. Every matrix of corank $r$ lies in the $\operatorname{G}_n$-orbit of
\[
x_r = \begin{pmatrix} I_{n-r} & 0 \\ 0 & 0 \end{pmatrix}
\]
where $I_{n-r}$ is the identity matrix of size $n-r$. Since stabilizers of points in one orbit are conjugate, it suffices to show $\operatorname{Stab}(x_r)$ is connected.

Let $g, h \in \operatorname{GL}_n(\mathbb{C})$ be partitioned into the same block structure
\[
g = \begin{pmatrix} A & B \\ C & D \end{pmatrix}, \quad h = \begin{pmatrix} P & Q \\ R & S \end{pmatrix}
\]
where $A$ and $P$ are $(n-r) \times (n-r)$ blocks. The stabilizer condition $gx_r = x_rh$ implies $A=P,C=0$ and $Q=0$.

Since $g$ and $h$ are invertible, their diagonal blocks $A$, $D$, and $S$ must also be invertible.
Thus, the stabilizer of $x_r$ takes the form:
\begin{equation}\label{stab}
\operatorname{Stab}(x_r) = \left\{ \left( \begin{pmatrix} A & B \\ 0 & D \end{pmatrix}, \begin{pmatrix} A & 0 \\ R & S \end{pmatrix} \right) \;\middle|\;
\begin{array}{l}
A \in \operatorname{GL}_{n-r}(\mathbb{C}),\ D,S \in \operatorname{GL}_r(\mathbb{C}),\\[2pt]
B,R^T \in \operatorname{M}_{n-r,r}(\mathbb{C})
\end{array}
\right\}.
\end{equation}
 
The Levi factor consisting of the block diagonal pairs determined by $(A,D,S)$ forms a subgroup isomorphic to $\operatorname{GL}_{n-r}(\mathbb{C}) \times \operatorname{GL}_{r}(\mathbb{C}) \times \operatorname{GL}_{r}(\mathbb{C})$. The unipotent radical consists of the pairs parameterized by $B$ and $R$; it is a normal subgroup isomorphic to the additive group of complex matrices $\operatorname{M}_{n-r,r}(\mathbb{C}) \oplus \operatorname{M}_{r, n-r}(\mathbb{C})$. Since the stabilizer is a semidirect product of two connected groups, the entire stabilizer group $\operatorname{Stab}(x_r)$ is connected.
\end{proof}

The above explicit description of stabilizers can help us to find the dimension of our strata. By the orbit--stabilizer theorem 
\[
    \dim\operatorname{X}_n^k=\dim\operatorname{G}_n-\dim\operatorname{Stab}(x_k)=2n^2-\dim\operatorname{Stab}(x_k).
\]
By Lemma~\ref{stab connected} (with $r=k$), the stabilizer group $\operatorname{Stab}(x_k)$ is the semidirect product of the Levi factor
$\operatorname{GL}_{n-k}(\mathbb{C})\times\operatorname{GL}_k(\mathbb{C})\times\operatorname{GL}_k(\mathbb{C})$, parametrized by $(A,D,S)$,
and the unipotent radical $\operatorname{M}_{n-k,k}(\mathbb{C})\oplus\operatorname{M}_{k,n-k}(\mathbb{C})$, parametrized by $(B,R)$. Hence
\[
    \dim\operatorname{Stab}(x_k)=\underbrace{(n-k)^2+2k^2}_{\text{Levi}}+\underbrace{2k(n-k)}_{\text{unipotent}}
    =(n-k)(n+k)+2k^2=n^2+k^2 .
\]
Therefore, $$\dim\operatorname{X}_n^k=2n^2-(n^2+k^2)=n^2-k^2.$$
Moreover, we can also calculate 
\begin{equation}\label{dim}
    \dim \overline{\operatorname{X}_n^k} = \max_{l\geq k}\{ \dim\operatorname{X}_n^l\} =  n^2-k^2 =\dim\operatorname{X}_n^k.
\end{equation}

Let $\Bbbk$ be a field and $ \operatorname{D}_{\operatorname{G}_n}^b(\operatorname{X}_n,\Bbbk)$ be the bounded derived category of $\operatorname{G}_n$-equivariant complexes on $\operatorname{X}_n$ with coefficients in $\Bbbk$. Let $\operatorname{Perv}_{\operatorname{G}_n}(\operatorname{X}_n,\Bbbk)\subset  \operatorname{D}_{\operatorname{G}_n}^b(\operatorname{X}_n,\Bbbk)$ be the full subcategory of $\operatorname{G}_n$-equivariant perverse sheaves on $\operatorname{X}_n$ with coefficients in $\Bbbk$. Moreover, we will denote the constant sheaf on any space $\operatorname{X}$ by $\underline{\Bbbk}_{\operatorname{X}}$.

Local systems are the building blocks of perverse sheaves. The following lemma describes the category of local systems on each stratum $\operatorname{X}_n^k$.
\begin{lemma}\label{loc}
For $0\leq k \leq n$, the category of local systems on $\operatorname{X}_n^k$ i.e., $\operatorname{Loc}_{\operatorname{G}_n}(\operatorname{X}_n^k, \Bbbk)$ is equivalent to the category of $\Bbbk$-vector spaces. 
\end{lemma}
\begin{proof}
Each stratum is a homogeneous $\operatorname{G}_n$-space with connected stabilizers using the Lemma \ref{stab connected}, so by \cite[Prop. 6.2.13]{achar2021perverse}, there are no nontrivial $\operatorname{G}_n$-equivariant local systems on $\operatorname{X}_n^k$. 
\end{proof}
Since vector spaces are projective, the equivariant category of local systems on each stratum has enough projectives. This information is important for our next lemma.
\begin{lemma}\label{thm:enough-proj}
The category $\operatorname{Perv}_{\operatorname{G}_n}(X_n,\Bbbk)$ has enough projectives.
\end{lemma}

\begin{proof}
Let
\begin{align*}
\operatorname{X}^{k}_n \hookrightarrow \overline{\operatorname{X}_n^k},\\
\overline{\operatorname{X}_n^{k-1}} \hookrightarrow \overline{\operatorname{X}_n^k}
\end{align*}
be the open and the complementary closed embeddings. These induce a recollement of equivariant derived categories 

\[
\operatorname{D}^b_{\operatorname{G}_n}(X^{k}_n,\Bbbk) \longrightarrow \operatorname{D}^b_{\operatorname{G}_n}(\overline{\operatorname{X}_n^k},\Bbbk) \longrightarrow \operatorname{D}^b_{\operatorname{G}_n}(\overline{\operatorname{X}_n^{k-1}},\Bbbk),
\] 
as in \cite[$\S$1.4.3]{beilinson2018faisceaux}. 

For $0\leq k\leq n$, the heart of the category $\operatorname{D}^b_{\operatorname{G}_n}({\operatorname{X}_n^k},\Bbbk)$ is 
$$\operatorname{Perv}_{\operatorname{G}_n}(\operatorname{X}_n^k, \Bbbk) \cong \operatorname{Loc}_{\operatorname{G}_n}(\operatorname{X}_n^k, \Bbbk)[\dim \operatorname{X}_n^k],$$ 
which is a length category with finitely many simple objects. Using the Lemma \ref{loc}, it has enough projectives.
Moreover, the heart of the category $\operatorname{D}^b_{\operatorname{G}_n}(\overline{\operatorname{X}_n^k},\Bbbk)$ is $\operatorname{Perv}_{\operatorname{G}_n}(\overline{\operatorname{X}_n^k}, \Bbbk)$, which is again a length category with finitely many simple objects for all $0\leq k\leq n$.

We will use induction on $k$ to show our result. For $k=0$, the heart of $\operatorname{D}^b_{\operatorname{G}_n}(\overline{\operatorname{X}_n^0},\Bbbk)$ is $$\operatorname{Perv}_{\operatorname{G}_n}(\operatorname{X}_n^0, \Bbbk) \cong \operatorname{Loc}_{\operatorname{G}_n}(\operatorname{X}_n^0, \Bbbk)[\dim \operatorname{X}_n^0]$$ and has enough projectives. 

Using induction on $k$ and \cite[Proposition 4.8]{cipriani2019perverse}, the heart of the glued
$t$-structure on $\operatorname{D}^b_{G_n}(\overline{\operatorname{X}_n^k},\Bbbk)$, namely $\operatorname{Perv}_{\operatorname{G}_n}(\overline{\operatorname{X}_n^k},\Bbbk)$, has enough projectives. Taking $k = n$ gives the lemma.
\end{proof}

When there are enough projective perverse sheaves and finitely many simple objects, the category of perverse sheaves can be described as modules over a finite-dimensional algebra, and therefore also
as a category of representations of a quiver with relations. The rest of the story is the quest to find this quiver.

\section{Building the quiver}
We establish some notation and review some basic results regarding the
representation theory of quivers, following \cite{assem2006elements}. A \emph{quiver}~$Q$ is an oriented graph, i.e.\ a pair $Q=(Q_0,Q_1)$ formed by a finite set of vertices $Q_0$ and a finite set of arrows $Q_1$. An arrow $a\in Q_1$ has a head (or target) $ha$ and a tail (or source) $ta$ which are elements of $Q_0$:
\[
  ta \xrightarrow{\;a\;} ha
\]
The $\Bbbk$-vector space with basis given by the (directed) paths in $Q$ has a
natural multiplication induced by concatenation of paths. The corresponding
$\Bbbk$-algebra is called the \emph{path algebra} of the quiver $Q$ and is denoted
$\Bbbk Q$.
 
A \emph{relation} in $Q$ is a $\Bbbk$-linear combination of paths of length at
least two having the same source and target. We define a \emph{quiver with
relations} $\widehat{Q}:=(Q,I)$ to be a quiver $Q$ together with a finite set of
relations $I$. The \emph{quiver algebra} of $\widehat{Q}$ is the quotient
$\Bbbk Q/\langle I\rangle$ of the path algebra by the ideal generated by the
relations. We always assume that the ideal of relations $\langle I\rangle$
contains any path whose length is large enough, so that the corresponding quiver
algebra is finite-dimensional (see \cite[Section~II.2]{assem2006elements}). We will often use the word quiver to refer to a quiver with relations.
 
A (finite-dimensional) representation $V$ of a quiver $\widehat{Q}$ is a family
of (finite-dimensional) vector spaces $\{V_x \mid x\in Q_0\}$ together with
linear maps $\{V(a)\colon V_{ta}\to V_{ha} \mid a\in Q_1\}$ satisfying the
relations induced by the elements of $I$. A morphism $\phi\colon V\to V'$ of two
representations $V,V'$ of $\widehat{Q}$ is a collection of linear maps
$\phi=\{\phi(x)\colon V_x\to V'_x \mid x\in Q_0\}$, such that for each
$a\in Q_1$ we have $\phi(ha)\circ V(a)=V'(a)\circ\phi(ta)$. We note that the data
of a representation of $\widehat{Q}$ is equivalent to that of a module over the
quiver algebra, and in fact, the category $\operatorname{rep}(\widehat{Q})$ of
finite-dimensional representations of $\widehat{Q}$ is equivalent to that of the
finitely generated $\Bbbk Q/\langle I\rangle$-modules
\cite[Section~III.1, Thm.~1.6]{assem2006elements}. This category is Abelian, Artinian, Noetherian, has enough projectives and injectives, and contains only finitely
many simple objects, seen as follows.
 
The (isomorphism classes of) simple objects in $\operatorname{rep}(\widehat{Q})$
are in bijection with the vertices of $Q$. For each $x\in Q_0$, the corresponding
simple $S^x$ is the representation with $(S^x)_x=\Bbbk$, $(S^x)_y=0$ for all
$y\in Q_0\setminus\{x\}$. A (non-zero) representation of $\widehat{Q}$ is called
\emph{indecomposable} if it is not isomorphic to a direct sum of two non-zero
representations. For each $x\in Q_0$, we let $P^x$ (resp.\ $I^x$) denote the
\emph{projective cover} (resp.\ \emph{injective envelope}) of $S^x$, as
constructed in \cite[Section~III.2]{assem2006elements}. In particular, for $y\in Q_0$, the
dimension of $(P^x)_y$ (resp.\ $(I^x)_y$) is given by the number of paths from
$x$ to $y$ (resp.\ from $y$ to $x$), considered up to the relations in $I$.
 
Given two quivers with relations, $\widehat{Q}=(Q,I)$ and
$\widehat{Q}'=(Q',I')$, we say that $\widehat{Q}'$ is a \emph{subquiver} of
$\widehat{Q}$, if $Q'$ is an (oriented) subgraph of $Q$, and the relations
generated by $I'$ contain the relations from $I$ that are induced from $Q$ to
$Q'$. Clearly, this gives a surjective map $\Bbbk Q/\langle I\rangle\to
\Bbbk Q'/\langle I'\rangle$ and $\operatorname{rep}(\widehat{Q}')$ is naturally a
full subcategory of $\operatorname{rep}(\widehat{Q})$.

We use this to recover the quiver from the category of perverse sheaves. The simple objects of the category will be in one-to-one correspondence with the vertices of the quiver. Moreover, the number of arrows from vertex $x$ to vertex $y$ will be calculated by finding the dimension of the first extension group, i.e., $\dim _\Bbbk \operatorname{Ext}^1(S^x,S^y)$ (from \cite[Lemma 2.12]{assem2006elements}), where $S^x$ and $S^y$ are the simple perverse sheaves corresponding to the vertices $x$ and $y$ respectively.

\subsection{The vertices}
The simple objects in $\operatorname{Perv}_{\operatorname{G}_n}(\operatorname{X}_n,\Bbbk)\subset  \operatorname{D}_{\operatorname{G}_n}^b(\operatorname{X}_n,\Bbbk)$ are the complexes $\operatorname{IC}(\operatorname{X}_n^k, L)$ where $L$ runs over irreducible $\operatorname{G}_n$-equivariant local systems on $\operatorname{X}_n^k$. Using the Lemma \ref{loc}, the only such irreducible local system is the trivial local system. 

Therefore,
$$\operatorname{IC}_k := \operatorname{IC}(\operatorname{X}_n^k, \underline{\Bbbk}_{\operatorname{X}_n^k}[\dim \operatorname{X}_n^k])$$
for $0\leq k \leq n$, are all the simple objects up to isomorphism in $\operatorname{Perv}_{\operatorname{G}_n}(\operatorname{X}_n,\Bbbk)$. This also tells us that there are $n+1$ vertices in the quiver associated to $\operatorname{Perv}_{\operatorname{G}_n}(\operatorname{X}_n,\Bbbk)$. 

\[\begin{tikzcd}
	0 & 1 & 2 & \cdots & n
\end{tikzcd}\]
The vertex $k$ in the above quiver corresponds to the simple perverse sheaf $\operatorname{IC}_k$.

We will give an alternative description of the $\operatorname{IC}_k$ which will help us compute their stalks.
Let 
$$\widetilde{\operatorname{X}_n^k} = \{(x,W) \in \overline{\operatorname{X}_n^k} \times \operatorname{Gr}(k,n) \ | \ W \subset \text{ker}(x)\}$$ 
where $\operatorname{Gr}(k,n)$ is the Grassmannian variety of $k$-dimensional subspaces in $\mathbb{C}^n$. Let $\operatorname{G}_n$ act on $\widetilde{\operatorname{X}_n^k}$ by $$(g_1,g_2)\cdot(x,W) = (g_1xg_2^{-1}, g_2\cdot W)$$ for all $(g_1,g_2)\in \operatorname{G}_n$. 
Let $\operatorname{G}_n$ act on $\operatorname{Gr}(k,n)$ by $(g_1,g_2)\cdot W = g_2W$, i.e., the first copy of $\operatorname{GL}_n(\mathbb{C})$ acts trivially and the second copy acts in the usual way. Then the second projection $p_k: \widetilde{\operatorname{X}_n^k} \to \operatorname{Gr}(k,n)$ is $\operatorname{G}_n$-equivariant, and the fibers are linear and of the same dimension. This makes $p_k$ a vector bundle over a smooth variety. Thus, $\widetilde{\operatorname{X}_n^k}$ is a smooth variety for all $k$. 

In fact, each $\operatorname{G}_n$-orbit of $\widetilde{\operatorname{X}_n^k}$ is open in its closure, hence a smooth locally closed subvariety.  
The orbits of $\widetilde{\operatorname{X}_n^k}$ are of the form $\pi_k^{-1}(\operatorname{X}_n^l)$ where $l\geq k$ and $\pi_k$ is the first projection map. Thus, we get the following stratification: $$\widetilde{\operatorname{X}_n^k} = \bigsqcup_{l\geq k} \pi_k^{-1}(\operatorname{X}_n^l).$$ 

\begin{lemma}
The first projection map $\pi_k : \widetilde{\operatorname{X}_n^k} \to \overline{\operatorname{X}_n^k}$ is proper and small with respect to $\operatorname{X}_n^k$.	
\end{lemma}
\begin{proof}
Consider the first projection map $\Pi_k:\overline{\operatorname{X}_n^k}\times \operatorname{Gr}(k,n)\to \overline{\operatorname{X}_n^k}$. Since $\operatorname{Gr}(k,n)$ is a projective variety, $\Pi_k$ is proper.
Moreover, $\widetilde{\operatorname{X}_n^k}$ is a closed subvariety of $\overline{\operatorname{X}_n^k}\times \operatorname{Gr}(k,n)$ which implies the restriction $ \pi_k= \Pi_k|_{\widetilde{\operatorname{X}_n^k}}$ is proper.

The biggest stratum of $\widetilde{\operatorname{X}_n^k}$ is $$\pi_k^{-1}(\operatorname{X}_n^k) = \{(x,W)\in \operatorname{X}_n^k \times \operatorname{Gr}(k,n)\ |\ W \subset \ker(x) \} = \{(x,\ker(x)) \  |\  x\in \operatorname{X}_n^k\} \cong \operatorname{X}_n^k.$$ Using \ref{dim}, we get $$\dim \ \widetilde{\operatorname{X}_n^k} = n^2-k^2.$$ For $l\geq k$ and $x_n^l\in \operatorname{X}_n^l$, consider the fiber over $x_n^l$, i.e., $\pi_k^{-1}(x_n^l)$. Since the dimension of $\ker(x_n^l)$ is $l$, we get
\begin{align*}
\pi_k^{-1}(x_n^l) &= \{ (x_n^l, W) \ | \ W\subset \ker(x_n^l) \text{ and } W\in \operatorname{Gr}(k,n)\}\\
&= \{(x_n^l, W) \ | \ W\in \operatorname{Gr}(k,l) \} \cong \operatorname{Gr}(k,l),
\end{align*}
which gives $$\dim \ \pi_k^{-1}(x_n^l) = \dim \ \operatorname{Gr}(k,l) = k(l-k).$$ 

Note that $\operatorname{X}_n^k$ is an open dense subset in $\overline{\operatorname{X}_n^k}$ and for $x_n^l\in \operatorname{X}_n^l$ where $l>k$, 
$$\dim \ \pi_k^{-1}(x_n^l) = k(l-k) < \frac{1}{2}(l^2-k^2) = \frac{1}{2}(\dim \ \widetilde{\operatorname{X}_n^k} - \dim \ \operatorname{X}_n^l).$$
Thus, the map $\pi_k : \widetilde{\operatorname{X}_n^k} \to \overline{\operatorname{X}_n^k}$ is small with respect to $\operatorname{X}_n^k$.
\end{proof}

\begin{corollary}
For $0\leq k \leq n$,
\begin{align}
\operatorname{IC}_k & \cong \pi_{k*}\underline{\Bbbk}_{\widetilde{\operatorname{X}_n^k}} [\dim \ \operatorname{X}_n^k] \label{eq1}.
\end{align}
\end{corollary}
\begin{proof}
Since the maps $\pi_k$ are small with respect to $\operatorname{X}_n^k$ and
\[
\pi_k^{-1}(\operatorname{X}_n^k)
=\operatorname{X}_n^k\times \operatorname{Gr}(k,k)
\cong \operatorname{X}_n^k,
\]
the result follows from \cite[Prop. 3.8.10]{achar2021perverse}.
\end{proof}

It becomes easier to calculate stalks with the above description of $IC$ objects. The following lemma gives a local description of our simple objects. Let ${}^p \operatorname{H}^i$ and ${}^p \tau^{\le i}$ be the functors for the perverse cohomology and truncation respectively.

\begin{lemma}
	For $n\geq l\geq k \geq 0$ and $t>-(l-k)^2$,
	\begin{align*}
			^p\operatorname{H}^t(\operatorname{IC}_k|_{\operatorname{X}_n^l}) &= 0 \\
			^p\operatorname{H}^t(\operatorname{IC}_k|_{\overline{\operatorname{X}_n^l}}) &= 0. 
	\end{align*}
\end{lemma}
\begin{proof}
Using the isomorphism \ref{eq1}, for $x_n^l\in \operatorname{X}_n^l$, 
$$\operatorname{H}^t((\pi_{k*}\underline{\Bbbk}_{\widetilde{\operatorname{X}_n^k}}[\dim  \operatorname{X}_n^k])_{x_n^l}) = \operatorname{H}^{t+\dim \ \operatorname{X}_n^k}_{singular}(\pi_k^{-1}(x_n^l)) = \operatorname{H}^{t+\dim \ \operatorname{X}_n^k}_{singular}(\operatorname{Gr}(k,l))$$ 
for all $k\leq l \leq n$.
The top cohomology of $\operatorname{Gr}(k,l)$ lies in degree $2k(l-k)$ which implies 
$$\operatorname{H}^t((\pi_{k*}\underline{\Bbbk}_{\widetilde{\operatorname{X}_n^k}} [\dim \ \operatorname{X}_n^k])_{x_n^l}) = 0$$ for $t> 2k(l-k) - \dim \ \operatorname{X}_n^k = -\dim \ \operatorname{X}_n^l - (l-k)^2$. 
This implies
$$^p\operatorname{H}^t(\pi_{k*}\underline{\Bbbk}_{\widetilde{\operatorname{X}_n^k}} [\dim \ \operatorname{X}_n^k]_{X_n^l}) = \operatorname{H}^{t-\dim \operatorname{X}_n^l}(\pi_{k*}\underline{\Bbbk}_{\widetilde{\operatorname{X}_n^k}} [\dim \ \operatorname{X}_n^k]_{X_n^l}) = 0$$ for $t>-(l-k)^2$. 

Since $\overline{\operatorname{X}_n^l} = \sqcup_{i\geq l} \operatorname{X}_n^i$,
and for $i\geq l$, $$^p\operatorname{H}^t(\pi_{k*}\underline{\Bbbk}_{\widetilde{\operatorname{X}_n^k}} [\dim \ \operatorname{X}_n^k]_{\operatorname{X}_n^i})=0$$ for all $t>-(l-k)^2\geq -(i-k)^2$, we get $^p\operatorname{H}^t(\pi_{k*}\underline{\Bbbk}_{\widetilde{\operatorname{X}_n^k}} [\dim \ \operatorname{X}_n^k]_{\overline{\operatorname{X}_n^l}}) = 0$ for $t>-(l-k)^2$ from \cite[Lemma 3.1.6]{achar2021perverse}.
\end{proof}

In particular, for the inclusion map, $i_{l,k}: \overline{\operatorname{X}_n^l} \xhookrightarrow{} \overline{\operatorname{X}_n^k}$, we have  
\begin{align}
i_{l,k}^*\operatorname{IC}_k \in\ {}^p \operatorname{D}_{\operatorname{G}_n}^b(\overline{\operatorname{X}_n^l},\Bbbk)^{\leq -(l-k)^2} \label{eq2}.
\end{align} Since each $\operatorname{IC}_k$ is Verdier self-dual, we get
\begin{align}
i_{l,k}^{!}\operatorname{IC}_k \cong \mathbb{D}(i_{l,k}^*\pi_{k*}\underline{\Bbbk}_{\widetilde{\operatorname{X}_n^k}} [\dim \ \operatorname{X}_n^k]) \in\ {}^p \operatorname{D}_{\operatorname{G}_n}^b(\overline{\operatorname{X}_n^l},\Bbbk)^{\geq (l-k)^2}. \label{eq3}
\end{align}

\subsection{The arrows}
In this section, we use the results above to compute $\operatorname{Ext}^1(\operatorname{IC}_k,\operatorname{IC}_l)$ for $0\leq k,l\leq n$.

\begin{lemma}\label{Equivariant cohomology}
	The first $\operatorname{G}_n$-equivariant cohomology of $\operatorname{X}_n$ vanishes, i.e.,
	$$\operatorname{H}^1_{\operatorname{G}_n}(\operatorname{X}_n,\Bbbk) = \operatorname{Hom}(\underline{\Bbbk}_{\operatorname{X}_n}, \underline{\Bbbk}_{\operatorname{X}_n}[1]) = 0.$$
\end{lemma}
\begin{proof}

Observe that $\operatorname{X}_n$ retracts $\operatorname{G}_n$-equivariantly onto the zero matrix via the homotopy $(t,x) \mapsto tx$.
Thus their equivariant cohomologies are isomorphic i.e.,
$$\operatorname{H}^1_{\operatorname{G}_n}(\operatorname{X}_n,\Bbbk) \cong \operatorname{H}^1_{\operatorname{G}_n}(\{0_n\},\Bbbk) \cong \operatorname{H}^1(\operatorname{BG}_n,\Bbbk)$$
where $\operatorname{BG}_n$ is the classifying space of $\operatorname{G}_n$.
Since $\operatorname{G}_n = \operatorname{GL}_n(\mathbb{C}) \times \operatorname{GL}_n(\mathbb{C})$, we get $\operatorname{BG}_n \simeq \operatorname{BGL}_n(\mathbb{C}) \times \operatorname{BGL}_n(\mathbb{C})$. From \cite[Theorem 14.5]{milnor1974characteristic}, the cohomology ring of $\operatorname{BGL}_n(\mathbb{C})$ is a polynomial ring generated by the universal Chern classes 
$$\operatorname{H}^*(\operatorname{BGL}_n(\mathbb{C}), \Bbbk) \cong \Bbbk[c_1, c_2, \dots, c_n],$$
where the topological degree of each Chern class is even (i.e., $\deg(c_i) = 2i$).

By the K\"unneth formula, $\operatorname{H}^*(\operatorname{BG}_n,\Bbbk)$ is the tensor product of two such polynomial rings. Since all generators lie in even degrees, the cohomology groups in all odd degrees must vanish. Therefore, $\operatorname{H}^1_{\operatorname{G_n}}(\operatorname{X}_n,\Bbbk) = 0$.
\end{proof}

In a similar fashion, the same holds for each orbit $\operatorname{X}_n^k$.
\begin{lemma}\label{Equivariant cohomology strata}
	The first $\operatorname{G}_n$-equivariant cohomology of $\operatorname{X}_n^k$ vanishes, i.e.,
	$$\operatorname{H}^1_{\operatorname{G}_n}(\operatorname{X}_n^k,\Bbbk) = \operatorname{Hom}(\underline{\Bbbk}_{\operatorname{X}_n^k}, \underline{\Bbbk}_{\operatorname{X}_n^k}[1]) = 0.$$
\end{lemma}
\begin{proof}
Using the orbit-stabilizer theorem, we have $$\operatorname{X}_n^k \cong \operatorname{G}_n/\operatorname{Stab}(x_k).$$ Moreover, 
$$\operatorname{H}^1_{\operatorname{G}_n}(\operatorname{X}_n^k,\Bbbk) \cong \operatorname{H}^1_{\operatorname{G}_n}(\operatorname{G}_n/\operatorname{Stab}(x_k),\Bbbk) \cong \operatorname{H}^1(\operatorname{BStab}(x_k),\Bbbk)$$ where $\operatorname{BStab}(x_k)$ is the classifying space of $\operatorname{Stab}(x_k)$.

From \ref{stab}, the unipotent radical of $\operatorname{Stab}(x_k)$ i.e., $\operatorname{M}_{n-k,k}(\mathbb{C})\oplus \operatorname{M}_{k,n-k}(\mathbb{C})$ is contractible. So, $\operatorname{Stab}(x_k)$ retracts to its Levi subgroup i.e., $\operatorname{GL}_{n-k}\times \operatorname{GL}_k\times \operatorname{GL}_k$.
Thus, $$\operatorname{H}^*(\operatorname{BStab}(x_k),\Bbbk) \cong \operatorname{H}^*(\operatorname{BGL}_{n-k}(\mathbb{C}), \Bbbk) \otimes \operatorname{H}^*(\operatorname{BGL}_k(\mathbb{C}), \Bbbk) \otimes \operatorname{H}^*(\operatorname{BGL}_k(\mathbb{C}), \Bbbk)$$ by the K\"unneth formula. Similar to Lemma \ref{Equivariant cohomology}, the cohomology groups survive only in even degrees. Therefore, $\operatorname{H}^1_{\operatorname{G}_n}(\operatorname{X}_n^k,\Bbbk) = 0$.
\end{proof}

The following lemma tells us that there are no loops in our associated quiver.
\begin{lemma}\label{loops}
For $0\leq k\leq n$, 
	$$\operatorname{Ext}^1(\operatorname{IC}_k,\operatorname{IC}_k)=0$$
\end{lemma}
\begin{proof}
Consider the distinguished triangle,
$$j_{k!}\underline{\Bbbk}_{\operatorname{X}_n^k}[\dim \operatorname{X}_n^k] \to \operatorname{IC}_k \to i_{k!}i_k^*\operatorname{IC}_k\to,$$ where $j_k : \operatorname{X}_n^k \xhookrightarrow{} \overline{\operatorname{X}_n^k}$ is the open embedding and $i_k$ the complementary closed embedding. Applying the functor $\operatorname{Hom}(-,\operatorname{IC}_k[1])$ and the adjoint relation, we get the following long exact sequence
\begin{multline*}
\operatorname{Hom}(\underline{\Bbbk}_{\operatorname{X}_n^k}[\dim \operatorname{X}_n^k],\underline{\Bbbk}_{\operatorname{X}_n^k}[\dim \operatorname{X}_n^k+1]) \leftarrow  \operatorname{Ext}^1(\operatorname{IC}_k,\operatorname{IC}_k)\\
 \leftarrow \operatorname{Hom}(i_k^*\operatorname{IC}_k,i_{k}^!\operatorname{IC}_k[1])\leftarrow.
\end{multline*}
Using the Lemma \ref{Equivariant cohomology strata}, we have 
$$\operatorname{Hom}(\underline{\Bbbk}_{\operatorname{X}_n^k}[\dim \operatorname{X}_n^k],\underline{\Bbbk}_{\operatorname{X}_n^k}[\dim \operatorname{X}_n^k+1] )=0.$$ 
From \cite[Lemma 3.3.4]{achar2021perverse}, we can see that $i_k^*\operatorname{IC}_k \in \ {}^p \operatorname{D}_{\operatorname{G}_n}^b(\overline{\operatorname{X}_n^{k+1}},\Bbbk)^{\leq -1}$ and 
$i_{k}^!\operatorname{IC}_k[1] \in \ {}^p \operatorname{D}_{\operatorname{G}_n}^b(\overline{\operatorname{X}_n^{k+1}},\Bbbk)^{\geq 0} $  which implies
$$ \operatorname{Hom}(i_k^*\operatorname{IC}_k,i_{k}^!\operatorname{IC}_k[1] )=0.$$ 
Thus, $$\operatorname{Ext}^1(\operatorname{IC}_k,\operatorname{IC}_k)=0$$ for all $0\leq k\leq n$.
\end{proof}

The following lemma tells us that there are no arrows between non-consecutive vertices. 
\begin{lemma}\label{Edges}
For $0\leq k,l\leq n$, and $l-k\geq 2$, 
\begin{align*}
	\operatorname{Ext}^1(\operatorname{IC}_k,\operatorname{IC}_l)&=0\\
	\operatorname{Ext}^1(\operatorname{IC}_l,\operatorname{IC}_k)&=0
\end{align*}
\end{lemma}
\begin{proof}
Let $i_{l,k} : \overline{\operatorname{X}_n^l} \xhookrightarrow{} \overline{\operatorname{X}_n^k}$.
Since $\operatorname{IC}_l$ is supported on $\overline{\operatorname{X}_n^l} \subset \overline{\operatorname{X}_n^k}$,
\begin{align*}
 \operatorname{Ext}^1(\operatorname{IC}_k, \operatorname{IC}_l) & =  \operatorname{Hom}(\operatorname{IC}_k, i_{l,k*}\operatorname{IC}_l[1]) \\    
 & = \operatorname{Hom}(i_{l,k}^*\operatorname{IC}_k, \operatorname{IC}_l[1])\\
 & = 0 && (\text{\ref{eq2}})
\end{align*}
and
\begin{align*}
 \operatorname{Ext}^1(\operatorname{IC}_l, \operatorname{IC}_k) & =  \operatorname{Hom}(i_{l,k*}\operatorname{IC}_l, \operatorname{IC}_k[1]) \\
 & = \operatorname{Hom}(i_{l,k!}\operatorname{IC}_l, \operatorname{IC}_k[1]) \\
 & = \operatorname{Hom}(\operatorname{IC}_l, i_{l,k}^!\operatorname{IC}_k[1]) \\
 & = 0. && (\text{\ref{eq3}})
\end{align*}
Hence, for $0\leq k,l\leq n$, and $l-k\geq 2$, 
\begin{align*}
	\operatorname{Ext}^1(\operatorname{IC}_k,\operatorname{IC}_l)&=0\\
	\operatorname{Ext}^1(\operatorname{IC}_l,\operatorname{IC}_k)&=0.
\end{align*}
\end{proof}

Let $$j_k : \operatorname{X}_n^k\xhookrightarrow{} \operatorname{X}_n$$ be the inclusion map of the stratum $\operatorname{X}_n^k$ in $\operatorname{X}_n$. We will prove some preliminary lemmas to construct the projective cover and injective envelope of $\operatorname{IC}_{0}$ and $\operatorname{IC}_n$.

\begin{lemma}\label{tm1}
Let $0\leq k\leq n-1$, $U_k := \operatorname{X}_n^k\cup \operatorname{X}_n^{k+1}$ and $f_k : U_k\to \overline{\operatorname{X}_n^k}$ be the open embedding. Then,
\begin{align*}
^p\operatorname{H}^0(f_{k*}(\operatorname{IC}_k|_{U_k})) &= \operatorname{IC}_k \\
^p\operatorname{H}^1(f_{k*}(\operatorname{IC}_k|_{U_k})) &= 0
\end{align*}
\end{lemma}
\begin{proof}
The map $i_{k+2,k}: \overline{\operatorname{X}_n^{k+2}} \xhookrightarrow{} \overline{\operatorname{X}_n^k}$ is the complementary closed embedding to $f_k$. We have a distinguished triangle
$$i_{k+2,k*}i_{k+2,k}^!\operatorname{IC}_k \to \operatorname{IC}_k \to f_{k*}(\operatorname{IC}_k|_{U_k}) \to .$$
Since $\operatorname{IC}_k$ is perverse, only the zeroth perverse cohomology is nonzero and 
$$^p\operatorname{H}^0(\operatorname{IC}_k) = \operatorname{IC}_k.$$
Using \ref{eq3} and the fact that $i_{k+2,k*}$ is $t$-exact, we get
$$^p\operatorname{H}^t(i_{k+2,k*}i_{k+2,k}^!\operatorname{IC}_k)=0$$ for $t\leq 3$.
Taking the long exact sequence of perverse cohomology of the above distinguished triangle, we get the desired isomorphisms.
\end{proof}

\begin{lemma}\label{tm2}
Let $0\leq k \leq n-1$, $h_k : \operatorname{X}_n^{k+1} \xhookrightarrow{} U_k$ be the closed embedding and $j_k : \operatorname{X}_n^k \xhookrightarrow{} \overline{\operatorname{X}_n^k}$ be the open embedding.
\begin{align*}
^p\operatorname{H}^0(j_{k+1*}h_{k}^!(\operatorname{IC}_k|_{U_k}))&=0\\
^p\operatorname{H}^1(j_{k+1*}h_{k}^!(\operatorname{IC}_k|_{U_k}))&= {}^p\operatorname{H}^0(j_{k+1*}\underline{\Bbbk}_{\operatorname{X}_n^{k+1}}[\dim  \operatorname{X}_n^{k+1}])	
\end{align*} 
\end{lemma}
\begin{proof}
From \ref{eq3}, we have $h_{k}^!(\operatorname{IC}_k|_{U_k}) \in \ {}^p \operatorname{D}^{\geq 1}$ and $j_{k+1*}$ is left $t$-exact, which implies $j_{k+1*}h_{k}^!(\operatorname{IC}_k|_{U_k}) \in \ {}^p \operatorname{D}^{\geq 1}$. Thus, $^p\operatorname{H}^0(j_{k+1*}h_{k}^!(\operatorname{IC}_k|_{U_k}))=0$.

Using the proper base change theorem, we can write $$\operatorname{IC}_k|_{U_k}\cong \pi_{k*}\underline{\Bbbk}_{\widetilde{\operatorname{X}_n^k}}[\dim  \operatorname{X}_n^k]|_{U_k} \cong \pi'_{k*}\underline{\Bbbk}_{\pi_k^{-1}(U_k)}[\dim  \operatorname{X}_n^k]$$ where $\pi'_{k} : \pi_k^{-1}(U_k) \xrightarrow{\pi_k} U_k$.

The term $h_{k}^!\pi_{k*}\underline{\Bbbk}_{\widetilde{\operatorname{X}_n^k}}[\dim  \operatorname{X}_n^k]|_{U_k} \cong h_{k}^!\pi'_{k*}\underline{\Bbbk}_{\pi_k^{-1}(U_k)}[\dim  \operatorname{X}_n^k]$ can be further simplified using the following Cartesian square
\[\begin{tikzcd}
	{\pi_k^{-1}(\operatorname{X}_n^{k+1})} && {\pi_k^{-1}(U_k)} \\
	\\
	{\operatorname{X}_n^{k+1}} && {U_k}
	\arrow["{h_k'}", from=1-1, to=1-3]
	\arrow["{\pi_k''}"', from=1-1, to=3-1]
	\arrow["{\pi_k'}", from=1-3, to=3-3]
	\arrow["{h_k}", from=3-1, to=3-3]
\end{tikzcd}\]
to get $$h_{k}^!\pi'_{k*}\underline{\Bbbk}_{\pi_k^{-1}(U_k)}[\dim  \operatorname{X}_n^k] \cong \pi''_{k*}h'^!_k  \underline{\Bbbk}_{\pi_k^{-1}(U_k)}[\dim  \operatorname{X}_n^k].$$ 
Let $\omega_X$ be the dualizing complex for the space $X$. Since $\pi_k^{-1}(U_k)$ is smooth and $\dim (\pi_k^{-1}(U_k)) = \dim \operatorname{X}_n^k$, we can write 
\begin{align*}
h'^!_k \underline{\Bbbk}_{\pi_k^{-1}(U_k)}[\dim  \operatorname{X}_n^k] &\cong  h'^!_k \omega_{\pi_k^{-1}(U_k)}[-\dim  \operatorname{X}_n^k]\\ 
&\cong  \omega_{\pi_k^{-1}(\operatorname{X}_n^{k+1})}[-\dim  \operatorname{X}_n^k]\\
&\cong  \underline{\Bbbk}_{\pi_k^{-1}(\operatorname{X}_n^{k+1})}[2{\dim (\pi_k^{-1}(\operatorname{X}^{k+1}_n))}-\dim  \operatorname{X}_n^k]\\ 	
&\cong  \underline{\Bbbk}_{\pi_k^{-1}(\operatorname{X}_n^{k+1})}[2(\dim \operatorname{X}^{k+1}_n+k)-\dim  \operatorname{X}_n^k]\\ 	
&\cong  \underline{\Bbbk}_{\pi_k^{-1}(\operatorname{X}_n^{k+1})}[\dim \operatorname{X}^{k+1}_n+2k+\dim \operatorname{X}^{k+1}_n-\dim  \operatorname{X}_n^k]\\
&\cong  \underline{\Bbbk}_{\pi_k^{-1}(\operatorname{X}_n^{k+1})}[\dim \operatorname{X}^{k+1}_n-1].
\end{align*}

Since $j_{k+1*}$ is left $t$-exact, we have the following
\begin{align*}
^p\operatorname{H}^1(j_{k+1*}h_{k}^!(\operatorname{IC}_k|_{U_k}))&\cong {}^p\operatorname{H}^1(j_{k+1*}\pi''_{k*}h'^!_k \underline{\Bbbk}_{\pi_k^{-1}(U_k)}[\dim  \operatorname{X}_n^k])\\
&\cong {}^p\operatorname{H}^1(j_{k+1*}\pi''_{k*}\underline{\Bbbk}_{\pi_k^{-1}(\operatorname{X}_n^{k+1})}[\dim  \operatorname{X}_n^{k+1}-1])\\
&\cong {}^p\operatorname{H}^{0}(j_{k+1*}  \pi''_{k*}\underline{\Bbbk}_{\pi_k^{-1}(\operatorname{X}_n^{k+1})}[\dim \operatorname{X}_n^{k+1}])\\
&\cong \ ^p\tau^{\leq 0}(j_{k+1*}  \pi''_{k*}\underline{\Bbbk}_{\pi_k^{-1}(\operatorname{X}_n^{k+1})}[\dim \operatorname{X}_n^{k+1}])\\
&\cong \ ^p\tau^{\leq 0} (j_{k+1*}{}^p\operatorname{H}^{ 0}(\pi''_{k*}\underline{\Bbbk}_{\pi_k^{-1}(\operatorname{X}_n^{k+1})}[\dim \operatorname{X}_n^{k+1}])).
\end{align*}

The fibers of $\pi''_k$ are isomorphic to $\mathbb{P}^k$. Thus, the cohomology of the fiber gives
\begin{align*}
{}^p\operatorname{H}^1(j_{k+1*}h_{k}^!(\operatorname{IC}_k|_{U_k})) &\cong {}^p\tau^{\leq 0}\big(j_{k+1*}\,{}^p\operatorname{H}^0(\pi''_{k*}\underline{\Bbbk}_{\pi_k^{-1}(\operatorname{X}_n^{k+1})}[\dim \operatorname{X}_n^{k+1}])\big)\\
&\cong {}^p\tau^{\leq 0}\big(j_{k+1*}\underline{\Bbbk}_{\operatorname{X}_n^{k+1}}[\dim \operatorname{X}_n^{k+1}]\big)\\
&\cong {}^p\operatorname{H}^0(j_{k+1*}\underline{\Bbbk}_{\operatorname{X}_n^{k+1}}[\dim \operatorname{X}_n^{k+1}]).
\end{align*}
\end{proof}

The following proposition will describe the composition series of some important perverse objects.
\begin{proposition}
\label{longest path}
Let $0\leq k \leq n-1$ and $j_k : \operatorname{X}_n^k \xhookrightarrow{} \overline{\operatorname{X}_n^k}$ be the inclusion map. Then, we get the following exact sequences
$$0\xrightarrow{} \operatorname{IC}_k \xrightarrow{} {}^p\operatorname{H}^0(j_{k*} \underline{\Bbbk}_{\operatorname{X}_n^{k}}[\dim  \operatorname{X}_n^k]) \xrightarrow{} {}^p\operatorname{H}^0(j_{k+1*} \underline{\Bbbk}_{\operatorname{X}_n^{k+1}}[\dim  \operatorname{X}_n^{k+1}]) \xrightarrow{} 0$$ and 
$$0\xrightarrow{}{}^p\operatorname{H}^0(j_{k+1!} \underline{\Bbbk}_{\operatorname{X}_n^{k+1}}[\dim  \operatorname{X}_n^{k+1}]) \xrightarrow{} {}^p\operatorname{H}^0(j_{k!} \underline{\Bbbk}_{\operatorname{X}_n^{k}}[\dim  \operatorname{X}_n^k]) \xrightarrow{} \operatorname{IC}_k \xrightarrow{} 0$$
\end{proposition}
\begin{proof}
Let $g_k : \operatorname{X}_n^k \xhookrightarrow{} U_k=\operatorname{X}_n^k\cup \operatorname{X}_n^{k+1}$ be the open embedding and $h_k : \operatorname{X}_n^{k+1} \xhookrightarrow{} U_k$ be the complementary closed embedding. 
We get a distinguished triangle
$$h_{k*}h_{k}^!(\operatorname{IC}_k|_{U_k}) \xrightarrow{} \operatorname{IC}_k|_{U_k} \xrightarrow{} g_{k*} \underline{\Bbbk}_{\operatorname{X}_n^{k}}[\dim \operatorname{X}_n^k] \xrightarrow{} .$$
Let $f_k : U_k\xhookrightarrow{} \overline{\operatorname{X}_n^k}$ be the inclusion map.
Applying the pushforward $f_{k*}$ to the above distinguished triangle we get
$$j_{k+1*}h_{k}^!(\operatorname{IC}_k|_{U_k}) \xrightarrow{} f_{k*}\operatorname{IC}_k|_{U_k} \xrightarrow{} j_{k*} \underline{\Bbbk}_{\operatorname{X}_n^{k}}[\dim \operatorname{X}_n^k] \xrightarrow{} .$$
Taking perverse cohomology, we get the following long exact sequence

\begin{align*}
^p\operatorname{H}^0(j_{k+1*}h_{k}^!(\operatorname{IC}_k|_{U_k})) \to & {}^p\operatorname{H}^0(f_{k*}\operatorname{IC}_k|_{U_k}) \to   {}^p\operatorname{H}^0(j_{k*} \underline{\Bbbk}_{\operatorname{X}_n^{k}}[\dim \operatorname{X}_n^k])\\ &\to {}^p\operatorname{H}^1(j_{k+1*}h_{k}^!(\operatorname{IC}_k|_{U_k})) \to {}^p\operatorname{H}^1(f_{k*}\operatorname{IC}_k|_{U_k}) \to
\end{align*}

Using the Lemma \ref{tm1} and Lemma \ref{tm2}, we get the desired result. Applying Verdier duality, we get the other short exact sequence.
\end{proof} 

\begin{corollary}\label{uniserial}
	For $0\leq k\leq n$, the perverse sheaf $^p \operatorname{H}^0(j_{k*} \underline{\Bbbk}_{\operatorname{X}_n^{k}}[\dim  \operatorname{X}_n^k])$ (respectively $^p \operatorname{H}^0(j_{k!} \underline{\Bbbk}_{\operatorname{X}_n^{k}}[\dim  \operatorname{X}_n^k])$) is uniserial with composition factors $\operatorname{IC}_k,  \ldots , \operatorname{IC}_n$ (respectively $\operatorname{IC}_n,  \ldots , \operatorname{IC}_k$).
\end{corollary}
\begin{proof}
We show by descending induction on $k$. For $k=n$, the stratum $\operatorname{X}_n^n=\{0\}$ is closed. Thus, we have
$${}^p\operatorname{H}^0(j_{n*}\underline{\Bbbk}_{\operatorname{X}_n^n}[\dim \operatorname{X}_n^n])={}^p\operatorname{H}^0(j_{n!}\underline{\Bbbk}_{\operatorname{X}_n^n}[\dim \operatorname{X}_n^n])=\operatorname{IC}_n,$$
which is simple.

Let $k<n$ and assume the claim for $k+1$. By Proposition \ref{longest path} there is an exact sequence
$$0\to \operatorname{IC}_k\to {}^p\operatorname{H}^0(j_{k*}\underline{\Bbbk}_{\operatorname{X}_n^k}[\dim \operatorname{X}_n^k])\to {}^p\operatorname{H}^0(j_{k+1*}\underline{\Bbbk}_{\operatorname{X}_n^{k+1}}[\dim \operatorname{X}_n^{k+1}])\to 0.$$
By induction, the composition factors of ${}^p\operatorname{H}^0(j_{k*}\underline{\Bbbk}_{\operatorname{X}_n^k}\allowbreak[\dim \operatorname{X}_n^k])$ are $\operatorname{IC}_k,\allowbreak\operatorname{IC}_{k+1},\allowbreak\ldots,\allowbreak\operatorname{IC}_n$, each occurring once.

We claim that $\operatorname{IC}_k$ is the unique simple subobject of ${}^p\operatorname{H}^0(j_{k*}\underline{\Bbbk}_{\operatorname{X}_n^k}[\dim \operatorname{X}_n^k])$. Let $S$ be a simple subobject, so $S\cong\operatorname{IC}_l$ for some $l\geq k$. Since $j_{k*}$ is left $t$-exact, $j_{k*}\underline{\Bbbk}_{\operatorname{X}_n^k}[\dim \operatorname{X}_n^k]\in{}^p\operatorname{D}^{\geq 0}$, and $S\in{}^p\operatorname{D}^{\leq 0}$. Hence
\begin{align*}
\operatorname{Hom}(S,{}^p\operatorname{H}^0(j_{k*}\underline{\Bbbk}_{\operatorname{X}_n^k}[\dim \operatorname{X}_n^k]))&=\operatorname{Hom}(S,j_{k*}\underline{\Bbbk}_{\operatorname{X}_n^k}[\dim \operatorname{X}_n^k])\\
&=\operatorname{Hom}(j_k^*S,\underline{\Bbbk}_{\operatorname{X}_n^k}[\dim \operatorname{X}_n^k]).
\end{align*}
If $l>k$, then $j_k^*\operatorname{IC}_l=0$ because $\operatorname{IC}_l$ is supported on $\overline{\operatorname{X}_n^l}$. This would give $\operatorname{Hom}(S,{}^p\operatorname{H}^0(j_{k*}\underline{\Bbbk}_{\operatorname{X}_n^k}[\dim \operatorname{X}_n^k]))=0$. So $S\cong\operatorname{IC}_k$, and since $\operatorname{IC}_k$ occurs only once as a composition factor, $S$ is the subobject $\operatorname{IC}_k$ from the sequence above.
So ${}^p\operatorname{H}^0(j_{k*}\underline{\Bbbk}_{\operatorname{X}_n^k}[\dim \operatorname{X}_n^k])$ is uniserial with composition factors $\operatorname{IC}_k,\operatorname{IC}_{k+1},\ldots,\operatorname{IC}_n$.

For ${}^p\operatorname{H}^0(j_{k!}\underline{\Bbbk}_{\operatorname{X}_n^k}[\dim \operatorname{X}_n^k])$ we apply Verdier duality $\mathbb{D}$. It is a contravariant exact autoequivalence of the category of perverse sheaves with
$$\mathbb{D}\big({}^p\operatorname{H}^0(j_{k*}\underline{\Bbbk}_{\operatorname{X}_n^k}[\dim \operatorname{X}_n^k])\big)\cong{}^p\operatorname{H}^0(j_{k!}\underline{\Bbbk}_{\operatorname{X}_n^k}[\dim \operatorname{X}_n^k])\quad\text{and}\quad\mathbb{D}\operatorname{IC}_l\cong\operatorname{IC}_l,$$
so it preserves uniseriality and reverses the order of composition factors. Hence ${}^p\operatorname{H}^0(j_{k!}\underline{\Bbbk}_{\operatorname{X}_n^k}[\dim \operatorname{X}_n^k])$ is uniserial with composition factors $\operatorname{IC}_n,\ldots,\operatorname{IC}_k$.
\end{proof}

\begin{lemma}\label{projective cover of 0}
	The perverse sheaf $^p\operatorname{H}^0(j_{0!} \underline{\Bbbk}_{\operatorname{X}_n^{0}}\allowbreak[\dim \operatorname{X}_n^0])$ (respectively $^p\operatorname{H}^0(j_{0*} \underline{\Bbbk}_{\operatorname{X}_n^{0}}\allowbreak[\dim \operatorname{X}_n^0])$) is the projective cover (respectively the injective envelope) of $\operatorname{IC}_{0}$.
\end{lemma}
\begin{proof}
Since $j_0$ is an open embedding, the functor $j_0^*$ is $t$-exact and we have
\begin{align*}
& \operatorname{Hom}({}^p\operatorname{H}^0(j_{0!}\underline{\Bbbk}_{\operatorname{X}_n^{0}}[\dim \operatorname{X}_n^0]),{}^p\operatorname{H}^0(j_{0!}\underline{\Bbbk}_{\operatorname{X}_n^{0}}[\dim \operatorname{X}_n^0]))\\
& = \operatorname{Hom}(^p\tau^{\geq 0}(j_{0!}\underline{\Bbbk}_{\operatorname{X}_n^{0}}[\dim \operatorname{X}_n^0]),{}^p\operatorname{H}^0(j_{0!}\underline{\Bbbk}_{\operatorname{X}_n^{0}}[\dim \operatorname{X}_n^0]))\\
& = \operatorname{Hom}(j_{0!}\underline{\Bbbk}_{\operatorname{X}_n^{0}}[\dim \operatorname{X}_n^0],{}^p\operatorname{H}^0 j_{0!}\underline{\Bbbk}_{\operatorname{X}_n^{0}}[\dim \operatorname{X}_n^0])\\
& = \operatorname{Hom}(\underline{\Bbbk}_{\operatorname{X}_n^{0}}[\dim \operatorname{X}_n^0], j_{0}^*({}^p\operatorname{H}^0 j_{0!}\underline{\Bbbk}_{\operatorname{X}_n^{0}}[\dim \operatorname{X}_n^0]))\\
& = \operatorname{Hom}(\underline{\Bbbk}_{\operatorname{X}_n^{0}}[\dim \operatorname{X}_n^0], {}^p\operatorname{H}^0 j_{0}^*j_{0!}\underline{\Bbbk}_{\operatorname{X}_n^{0}}[\dim \operatorname{X}_n^0])\\
& = \operatorname{Hom}(\underline{\Bbbk}_{\operatorname{X}_n^{0}}[\dim \operatorname{X}_n^0], \underline{\Bbbk}_{\operatorname{X}_n^{0}}[\dim \operatorname{X}_n^0]) \cong \Bbbk. 
\end{align*} 
Thus, the object $^p\operatorname{H}^0(j_{0!}\underline{\Bbbk}_{\operatorname{X}_n^{0}}[\dim \operatorname{X}_n^0])$ is indecomposable.

Moreover,
\begin{align*}
\operatorname{Hom}(j_{0!}\underline{\Bbbk}_{\operatorname{X}_n^{0}}[\dim \operatorname{X}_n^0], \operatorname{IC}_k[1]) & = \operatorname{Hom}( \underline{\Bbbk}_{\operatorname{X}_n^{0}}[\dim \operatorname{X}_n^0], j_{0}^!\operatorname{IC}_k[1])\\
& = \operatorname{Hom}( \underline{\Bbbk}_{\operatorname{X}_n^{0}}[\dim \operatorname{X}_n^0], j_{0}^*\operatorname{IC}_k[1])
\end{align*}
and $$
j_{0}^*\operatorname{IC}_k[1]=\begin{cases}
			 \underline{\Bbbk}_{\operatorname{X}_n^{0}}[\dim \operatorname{X}_n^0+1], & \text{if $k=0$}\\
            0, & \text{otherwise}
		 \end{cases}.
$$ From the Lemma \ref{Equivariant cohomology strata}, we get $\operatorname{Hom}(j_{0!}\underline{\Bbbk}_{\operatorname{X}_n^{0}}[\dim \operatorname{X}_n^0], \operatorname{IC}_k[1])=0$ for all $0\leq k \leq n$. 

Consider the distinguished triangle
$$ j_{0!}\underline{\Bbbk}_{\operatorname{X}_n^{0}}[\dim \operatorname{X}_n^0] \xrightarrow{}{}^p\operatorname{H}^{0}(j_{0!}\underline{\Bbbk}_{\operatorname{X}_n^{0}}[\dim \operatorname{X}_n^0])\xrightarrow{} \ ^p\tau^{<0}j_{0!}\underline{\Bbbk}_{\operatorname{X}_n^{0}}[\dim \operatorname{X}_n^0][1] \xrightarrow{} .$$
Applying the functor $\operatorname{Hom}(-,\operatorname{IC}_k[1])$ to the distinguished triangle, we get the following long exact sequence

\begin{align*}
\operatorname{Hom}(^p\tau^{<0}j_{0!}\underline{\Bbbk}_{\operatorname{X}_n^{0}}[\dim \operatorname{X}_n^0], \operatorname{IC}_k)\xrightarrow{}\ & \operatorname{Ext}^1({}^p\operatorname{H}^{0}(j_{0!}\underline{\Bbbk}_{\operatorname{X}_n^{0}}[\dim \operatorname{X}_n^0]), \operatorname{IC}_k) \\ 
& \xrightarrow{} \operatorname{Hom}(j_{0!}\underline{\Bbbk}_{\operatorname{X}_n^{0}}[\dim \operatorname{X}_n^0],\operatorname{IC}_k[1])\xrightarrow{}.
\end{align*}

Since $^p\tau^{<0}j_{0!}\underline{\Bbbk}_{\operatorname{X}_n^{0}}[\dim \operatorname{X}_n^0]\in \ {}^p \operatorname{D}^{<0}$ and  $\operatorname{IC}_k \in \ {}^p \operatorname{D}^{\geq0}$, we get $$\operatorname{Hom}(^p\tau^{<0}j_{0!}\underline{\Bbbk}_{\operatorname{X}_n^{0}}[\dim \operatorname{X}_n^0], \operatorname{IC}_k)=0.$$
Hence, $\operatorname{Hom}(j_{0!}\underline{\Bbbk}_{\operatorname{X}_n^{0}}[\dim \operatorname{X}_n^0], \operatorname{IC}_k[1])=0$ implies 
$$\operatorname{Ext}^1({}^p\operatorname{H}^{0}(j_{0!}\underline{\Bbbk}_{\operatorname{X}_n^{0}}[\dim \operatorname{X}_n^0]), \operatorname{IC}_k)=0.$$
Using the Proposition \ref{longest path}, we see $^p\operatorname{H}^0(j_{0!}\underline{\Bbbk}_{\operatorname{X}_n^{0}}[\dim \operatorname{X}_n^0])$ has a unique simple quotient i.e., $\operatorname{IC}_{0}$. Hence, it is the projective cover of $\operatorname{IC}_{0}$. Using Verdier duality, $\mathbb{D}( ^p\operatorname{H}^0(j_{0!}\underline{\Bbbk}_{\operatorname{X}_n^{0}}[\dim \operatorname{X}_n^0])) \cong {}^p\operatorname{H}^0(j_{0*}\underline{\Bbbk}_{\operatorname{X}_n^{0}}[\dim \operatorname{X}_n^0]) $, we get the injective envelope of $\operatorname{IC}_{0}$.
\end{proof}

We can also construct the injective envelope and the projective cover of $\operatorname{IC}_n$.
\begin{corollary}\label{projective cover of n}
Let $\mathbb{T}$ be the Fourier–Sato  transform functor. Then the perverse sheaf $\mathbb{T}({}^p\operatorname{H}^0(j_{0!}\underline{\Bbbk}_{\operatorname{X}_n^{0}}[\dim \operatorname{X}_n^0]))$ (respectively $\mathbb{T}({}^p\operatorname{H}^0(j_{0*}\Bbbk[\dim \operatorname{X}_n^0])))$ is the projective cover (respectively the injective envelope) of $\operatorname{IC}_n$.
\end{corollary}
\begin{proof}
The functor $\mathbb{T}$ is an equivalence of categories that preserves projectives, injectives and simples. It also takes the constant sheaf $\operatorname{IC}_{0}$ to the skyscraper sheaf $\operatorname{IC}_n$. Since $^p\operatorname{H}^0(j_{0!}\underline{\Bbbk}_{\operatorname{X}_n^{0}}[\dim \operatorname{X}_n^0])$ is the projective cover and $^p\operatorname{H}^0(j_{0*}\underline{\Bbbk}_{\operatorname{X}_n^{0}}[\dim \operatorname{X}_n^0])$  is the injective envelope of $\operatorname{IC}_0$, we get our result.
\end{proof}

\begin{remark}\label{multiplicity one}
Using the Corollary \ref{uniserial} and the Corollary \ref{projective cover of n}, the multiplicity of $\operatorname{IC}_k$ in the projective cover of $\operatorname{IC}_{0}$ and the projective cover of $\operatorname{IC}_n$ is one.
\end{remark}

Using the Lemma \ref{projective cover of 0} and the Corollary \ref{uniserial}, the composition series of the projective cover of $\operatorname{IC}_{0}$ gives us the following path in the associated quiver:
\[\begin{tikzcd}
	0 && 1 && 2 && \cdots && n
	\arrow["{u_0}", from=1-1, to=1-3]
	\arrow["{u_1}", from=1-3, to=1-5]
	\arrow["{u_2}", from=1-5, to=1-7]
	\arrow["{u_{n-1}}", from=1-7, to=1-9].
\end{tikzcd}\] Note that there is only one arrow between consecutive vertices because the multiplicity of each $\operatorname{IC}_k$ in the projective cover of $\operatorname{IC}_{0}$ i.e., $^p\operatorname{H}^0(j_{0!}\underline{\Bbbk}_{\operatorname{X}_n^{0}}[\dim \operatorname{X}_n^0])$ is one.
By Verdier duality, there must also be an arrow in the opposite direction, i.e., 
\[\begin{tikzcd}
	0 && 1 && 2 && \cdots && n
	\arrow["{u_0}", shift left, from=1-1, to=1-3]
	\arrow["{v_0}", shift left, from=1-3, to=1-1]
	\arrow["{u_1}", shift left, from=1-3, to=1-5]
	\arrow["{v_1}", shift left, from=1-5, to=1-3]
	\arrow["{u_2}", shift left, from=1-5, to=1-7]
	\arrow["{v_2}", shift left, from=1-7, to=1-5]
	\arrow["{u_{n-1}}", shift left, from=1-7, to=1-9]
	\arrow["{v_{n-1}}", shift left, from=1-9, to=1-7]
\end{tikzcd}\]

From the Lemma \ref{loops} and the Lemma \ref{Edges}, there are no loops and no arrows between non-consecutive vertices. Thus, at the level of underlying quivers, we have found all the arrows.

\section{The main theorem}
L\H{o}rincz and Walther \cite{lőrincz2019categoriesequivariantdmodules} showed the category of $\operatorname{G}_n$-equivariant $D$-modules on $\operatorname{X}_n$ is equivalent to the category of representations of quiver $\widehat{AA_n}$ where
\[\widehat{AA_n} = \begin{tikzcd}
	0 && 1 && 2 && \cdots && n
	\arrow["{u_0}", shift left, from=1-1, to=1-3]
	\arrow["{v_0}", shift left, from=1-3, to=1-1]
	\arrow["{u_1}", shift left, from=1-3, to=1-5]
	\arrow["{v_1}", shift left, from=1-5, to=1-3]
	\arrow["{u_2}", shift left, from=1-5, to=1-7]
	\arrow["{v_2}", shift left, from=1-7, to=1-5]
	\arrow["{u_{n-1}}", shift left, from=1-7, to=1-9]
	\arrow["{v_{n-1}}", shift left, from=1-9, to=1-7]
\end{tikzcd}\]with the relations 
\begin{align*}
u_iv_i & = 0 = v_iu_i. 
\end{align*}
We have the quiver as described in the above section but we should also describe relations between the arrows $u_i$'s and $v_i$'s. On the level of the quiver, it matches with $\widehat{AA_n}$. We will show that it also has the same relations.

Let $\operatorname{Perv}_{\operatorname{G}_n}(\operatorname{X}_n,\Bbbk)_n$ be the full subcategory of $\operatorname{Perv}_{\operatorname{G}_n}(\operatorname{X}_n,\Bbbk)$ consisting of $\operatorname{G}_n$-equivariant perverse sheaves on $\operatorname{X}_n$ that do not have $\operatorname{IC}_n$ as a composition factor. We will try to understand this subcategory and how much information it contains to understand $\operatorname{Perv}_{\operatorname{G}_n}(\operatorname{X}_n,\Bbbk)$.

Let $\operatorname{X}_{1,1}$ be the principal open subset of matrices in $\operatorname{X}_n$ whose $(1,1)$ entry is nonzero and  
$$\operatorname{H} :=
\left\{ 
\begin{pmatrix} x & 0 \\ v & A \end{pmatrix} \times
\begin{pmatrix} y & w \\ 0 & B \end{pmatrix} \bigg{|}\ x,y\in \mathbb{C}^{\times}, v,w^T \in \mathbb{C}^{n-1} \text{ and } (A,B) \in G_{n-1}
\right\}$$
be a subgroup of $\operatorname{G}_n$. Observe that $\operatorname{X}_n^n=\{0\}$ is the only orbit contained entirely in the complement of $\operatorname{X}_{1,1}$. Moreover, the subset $\operatorname{X}_{1,1}$ is $\operatorname{H}$-stable which gives the following:

\begin{lemma} 
Let $j: \operatorname{X}_{1,1}\xhookrightarrow{}\operatorname{X}_n$ be the inclusion map. Then 
\begin{align}\label{emb} 
j^*: \operatorname{Perv}_{\operatorname{G}_n}(\operatorname{X}_n,\Bbbk)_n & \xhookrightarrow{} \operatorname{Perv}_{\operatorname{H}}(\operatorname{X}_{1,1},\Bbbk) 
\end{align}
is exact and fully faithful.
\end{lemma}
\begin{proof}
Exactness holds because $j$ is an open embedding. Let $F,G\in \operatorname{Perv}_{\operatorname{G}_n}(\operatorname{X}_n,\Bbbk)_n$. Let $i$ be the complementary closed embedding to $j$ and consider the  distinguished triangle,
$$i_!i^!G\xrightarrow{}G\xrightarrow{}j_*j^*G\xrightarrow{}.$$
Applying the functor $\operatorname{Hom}(F,-)$, we get
$$\operatorname{Hom}(F,i_!i^!G) \xrightarrow{} \operatorname{Hom}(F,G) \xrightarrow{} \operatorname{Hom}(F,j_*j^*G)\xrightarrow{} \operatorname{Hom}(F,i_!i^!G[1])\xrightarrow{}.$$

Observe that $i_*{}^p\operatorname{H}^0(i^!G)$ (respectively $ i_*{}^p\operatorname{H}^0(i^*F)$) is a subobject (respectively quotient) of $G$ (respectively $F$), hence lies in $\operatorname{Perv}_{\operatorname{G}_n}(\operatorname{X}_n, \Bbbk)$. They are supported on the complement of $\operatorname{X}_{1,1}$. The only orbit contained entirely in the complement of $\operatorname{X}_{1,1}$ is $\operatorname{X}_n^n$, which implies that the only simple subobject they may contain is $\operatorname{IC}_n$. Since $F,G\in \operatorname{Perv}_{\operatorname{G}_n}(\operatorname{X}_n,\Bbbk)_n$, we get 
\begin{align*}
	i_*{}^p\operatorname{H}^0(i^!G)&=0\\
	i_*{}^p\operatorname{H}^0(i^*F)&=0.
\end{align*}
This shows $i^!G\in \ {}^p \operatorname{D}^{\geq 1}$ and 
$i^*F\in \ {}^p \operatorname{D}^{\leq -1}$.

By adjunction, and since $i$ is a closed embedding,
$$\operatorname{Hom}(F,i_!i^!G[k])= \operatorname{Hom}(i^*F,i^!G[k]) =0$$ for $k=0,1$. Hence,
$$\operatorname{Hom}(F,G) \cong \operatorname{Hom}(F,j_*j^*G).$$
Using adjunction for $j_*$ i.e., $$\operatorname{Hom}(F,G) \cong \operatorname{Hom}(F,j_*j^*G) \cong \operatorname{Hom}(j^*F,j^*G),$$ we prove the result.
\end{proof}

\begin{lemma}\label{embedding of category}
There is a fully faithful functor  $$F:\operatorname{Perv}_{\operatorname{G}_n}(\operatorname{X}_n,\Bbbk)_n \xhookrightarrow{}\operatorname{Perv}_{\operatorname{G}_{n-1}}(\operatorname{X}_{n-1},\Bbbk).$$
\end{lemma}
\begin{proof}
We embed $\operatorname{X}_{n-1}$ in $\operatorname{X}_{1,1}$ by sending $M\in \operatorname{X}_{n-1}$ to $\begin{pmatrix} 1 & 0 \\ 0 & M \end{pmatrix} \in \operatorname{X}_{1,1}.$

Set $\operatorname{G}'_n:= \operatorname{G}_{n-1}\times \mathbb{C}^{\times}$ and embed it in $\operatorname{H}$ by sending $(A,B,c)\in \operatorname{G}'_n$ to $\begin{pmatrix} c & 0 \\ 0 & A \end{pmatrix}\times \begin{pmatrix} c & 0 \\ 0 & B \end{pmatrix} \in \operatorname{H}$.
Since $\mathbb{C}^{\times} \subset \operatorname{H}$ acts trivially on the copy of $\operatorname{X}_{n-1} \subset \operatorname{X}_{1,1}$, we get 
\begin{align}
\operatorname{Perv}_{\operatorname{G}_{n-1}}(X_{n-1},\Bbbk)&\cong \operatorname{Perv}_{\operatorname{G}'_n}(X_{n-1},\Bbbk). \label{c}
\end{align}
One can check that the natural map 
\begin{align*}
\phi : \operatorname{H}\times^{\operatorname{G}'_n} \operatorname{X}_{n-1} &\to \operatorname{X}_{1,1}\\
(h,X) &\mapsto h\cdot X 
\end{align*} is well defined. We can also construct the inverse map 
\begin{align*}
    \psi : \operatorname{X}_{1,1} &\to \operatorname{H}\times^{\operatorname{G}'_n} \operatorname{X}_{n-1} \\
\begin{pmatrix} x & y \\ z & A \end{pmatrix} &\mapsto \left(\left(\begin{pmatrix} x & 0 \\ z & I_{n-1} \end{pmatrix}, \begin{pmatrix} 1 & -x^{-1}y \\ 0 & I_{n-1} \end{pmatrix}\right),A-x^{-1}zy\right) 
\end{align*}
 which gives an isomorphism as $\operatorname{H}$-varieties, i.e., 
\begin{align}
\operatorname{H}\times^{\operatorname{G}'_n} \operatorname{X}_{n-1} &\cong \operatorname{X}_{1,1}. \label{Hvar}
\end{align}Using the induction equivalence \cite[Theorem 6.5.10]{achar2021perverse}, the fact that $j^*$ is fully faithful, and the above isomorphism, we obtain an embedding of the category $F$ as shown below
\[\begin{tikzcd}[column sep=small]
	{\operatorname{Perv}_{\operatorname{G}_n}(\operatorname{X}_n, \Bbbk)_n} && {\operatorname{Perv}_{\operatorname{H}}(\operatorname{X}_{1,1}, \Bbbk)} && {\operatorname{Perv}_{\operatorname{H}}(\operatorname{H}\times^{\operatorname{G}'_n} \operatorname{X}_{n-1}, \Bbbk)} \\
	\\
	&&&& {\operatorname{Perv}_{\operatorname{G}_n'}(\operatorname{X}_{n-1}, \Bbbk)} \\
	\\
	&&&& {\operatorname{Perv}_{\operatorname{G}_{n-1}}(\operatorname{X}_{n-1}, \Bbbk)}
	\arrow["{\ref{emb}}", from=1-1, to=1-3]
	\arrow["{\text{embedding of category } F}"', from=1-1, to=5-5]
	\arrow["{\ref{Hvar}}", from=1-3, to=1-5]
	\arrow["{\text{Induction equivalence}}", from=1-5, to=3-5]
	\arrow["{\ref{c}}", from=3-5, to=5-5]
\end{tikzcd}\]
\end{proof}

For $0\leq k\leq n$ let $P_k$ be the projective cover of $\operatorname{IC}_k$ in $\operatorname{Perv}_{\operatorname{G}_n}(\operatorname{X}_n,\Bbbk)$, and for $0\leq k\leq n-1$ let $\operatorname{IC}'_k$ and $P'_k$ be the simple objects of $\operatorname{Perv}_{\operatorname{G}_{n-1}}(\operatorname{X}_{n-1},\Bbbk)$ and their projective covers (exists by Lemma \ref{thm:enough-proj}). Let
$$E:\operatorname{Perv}_{\operatorname{H}}(\operatorname{X}_{1,1},\Bbbk)\xrightarrow{\ \sim\ }\operatorname{Perv}_{\operatorname{G}_{n-1}}(\operatorname{X}_{n-1},\Bbbk)$$
be the composite of the equivalences \eqref{Hvar}, the induction equivalence and \eqref{c} in the proof of Lemma \ref{embedding of category}.
\begin{lemma}\label{no quotient on Z}
Let $j:\operatorname{X}_{1,1}\hookrightarrow\operatorname{X}_n$ be the open embedding, $i$ be the complementary closed embedding. Then $${}^p\operatorname{H}^0(i^*P_{k})=0$$ for $0\leq k\leq n-1$.
\end{lemma}

\begin{proof}
For $0\leq k\leq n-1$, applying perverse cohomology to the distinguished triangle
$$j_!j^*P_k\longrightarrow P_k\longrightarrow i_*i^*P_k\longrightarrow$$ 
gives an exact sequence
$${}^p\operatorname{H}^0(j_!j^*P_k)\longrightarrow P_k\longrightarrow{}^p\operatorname{H}^0(i_*i^*P_k)\longrightarrow{}^p\operatorname{H}^1(j_!j^*P_k).$$
Since $j^*$ is $t$-exact and $j_!$ is right $t$-exact, we have $j_!j^*P_k\in{}^p\operatorname{D}^{\leq0}$ which implies $${}^p\operatorname{H}^1(j_!j^*P_k)=0.$$
Since $i_*$ is $t$-exact, we have ${}^p\operatorname{H}^0(i_*i^*P_k)=i_*{}^p\operatorname{H}^0(i^*P_k)$ and
$$P_k\twoheadrightarrow i_*{}^p\operatorname{H}^0(i^*P_k)$$
is a surjective map. Since $i_*{}^p\operatorname{H}^0(i^*P_k)$ is a quotient of a $\operatorname{G}_n$-equivariant perverse sheaf $P_k$, it is $\operatorname{G}_n$-equivariant. 

Suppose $i_*{}^p\operatorname{H}^0(i^*P_k)\neq 0$. Any simple subobject of $\operatorname{G}_n$ equivariant perverse sheaf $i_*{}^p\operatorname{H}^0(i^*P_k)$ should be supported on a $\operatorname{G}_n$-stable closed subset of $\operatorname{X}_n\backslash \operatorname{X}_{1,1}$. The only orbit contained in $\operatorname{X}_n\backslash \operatorname{X}_{1,1}$ is $\operatorname{X}^n_n=\{0\}$. Thus, all composition factors of $i_*{}^p\operatorname{H}^0(i^*P_k)$ are $\operatorname{IC}_n$. Moreover, $i_*{}^p\operatorname{H}^0(i^*P_k)$ is a non-zero quotient of $P_k$, so it has a simple quotient, which is then a unique simple quotient of $P_k$, i.e., $\operatorname{IC}_k\not \cong\operatorname{IC}_n$. This gives a contradiction.

Hence $i_*{}^p\operatorname{H}^0(i^*P_k)=0$. Since $i$ is a closed embedding and $i_*$ is faithful, we get ${}^p\operatorname{H}^0(i^*P_k)=0$.
\end{proof}

For an object $M$ and simple $S$ in our category, we denote the multiplicity of $S$ in $M$ by $[M:S]$. 
The following Lemma shows us how multiplicities of first $n-1$ simples in first $n-1$ projective covers is bounded.
\begin{lemma}\label{bound on multiplicity}
For $0\leq k,l\leq n-1$ we have $[P_k:\operatorname{IC}_l]\leq[P'_k:\operatorname{IC}'_l]$.
\end{lemma}
\begin{proof}
Let $j:\operatorname{X}_{1,1}\hookrightarrow\operatorname{X}_n$ and $i$ be the complementary closed embedding.
Since $0\notin\operatorname{X}_{1,1}$, we have $j^*\operatorname{IC}_n=0$. For $t\leq n-1$, the simple object $j^*\operatorname{IC}_t$ corresponds to the strata $\operatorname{X}^t_n\cap\operatorname{X}_{1,1}$, which \eqref{Hvar} identifies with $\operatorname{H}\times^{\operatorname{G}'_n}\operatorname{X}^c_{n-1}$. 
Hence, $$Ej^*\operatorname{IC}_t\cong\operatorname{IC}'_t,$$ and these are all the simple objects of $\operatorname{Perv}_{\operatorname{G}_{n-1}}(\operatorname{X}_{n-1},\Bbbk)$. Since $Ej^*$ is exact, for every $M$ and $l\leq n-1$
$$[M:\operatorname{IC}_l]=[Ej^*M:\operatorname{IC}'_l].$$

Applying the functor $\operatorname{Hom}(P_k, - )$ to the distinguished triangle
$$i_!i^!\operatorname{IC}_t \to \operatorname{IC}_t \to j_*j^*\operatorname{IC}_t \to$$ we get an exact sequence
$$\operatorname{Hom}(P_k, i_!i^!\operatorname{IC}_t)\to \operatorname{Hom}(P_k,\operatorname{IC}_t)\to \operatorname{Hom}(P_k, j_*j^*\operatorname{IC}_t)\to \operatorname{Hom}(P_k,i_!i^!\operatorname{IC}_t[1])\to.$$
For $t\leq n-1$, the perverse sheaf $i_*{}^p\operatorname{H}^0(i^!\operatorname{IC}_t)$ is a subobject of $\operatorname{IC}_t$, hence $\operatorname{G}_n$-equivariant and is supported on $\{0\}$. Since $\operatorname{IC}_t$ is simple and $t\neq n$, it is zero and $$i^!\operatorname{IC}_t\in{}^p\operatorname{D}^{\geq1}.$$ 
By Lemma \ref{no quotient on Z}, we get $$\operatorname{Hom}(P_k,i_!i^!\operatorname{IC}_t[m])=\operatorname{Hom}(i^*P_k,i^!\operatorname{IC}_t[m])=0$$ for $m=0,1$. 
Therefore, 
$$\operatorname{Hom}(j^*P_k,j^*\operatorname{IC}_t)\cong\operatorname{Hom}(P_k,j_*j^*\operatorname{IC}_t)\cong\operatorname{Hom}(P_k,\operatorname{IC}_t),$$
which is $\Bbbk$ if $t=k$ and $0$ otherwise. Applying equivalence $E$, the object $Ej^*P_k$ has simple quotient $\operatorname{IC}'_k$, so it is a quotient of $P'_k$. Therefore
\begin{equation*}
[P_k:\operatorname{IC}_l]=[Ej^*P_k:\operatorname{IC}'_l]\leq[P'_k:\operatorname{IC}'_l].\qedhere
\end{equation*}
\end{proof}

\begin{theorem}
Let $\operatorname{X}_n=\operatorname{M}_n(\mathbb{C})$ and $\operatorname{G}_n = \operatorname{GL}_n(\mathbb{C}) \times \operatorname{GL}_n(\mathbb{C})$. Then there is an equivalence of categories $$\operatorname{Perv}_{\operatorname{G}_n}(\operatorname{X}_n,\Bbbk) \cong \text{rep}(\widehat{AA_n})$$ for all $n\geq 1$.
\end{theorem}
\begin{proof}
We will prove this statement by induction on $n$.
 For $n=1$. Here $\operatorname{X}_1=\mathbb{C}$ has two orbits, $\operatorname{X}_1^0=\mathbb{C}^{\times}$ and $\operatorname{X}_1^1=\{0\}$. By the previous section, the quiver $Q$ of $\operatorname{Perv}(\operatorname{X}_1)$ has two vertices $0$ and $1$, one arrow $u_0\colon 0\to 1$, one arrow $v_0\colon 1\to 0$, and no loops. Let $P_0$ and $P_1$ be the projective covers of $\operatorname{IC}_0$ and $\operatorname{IC}_1$. By Lemma~\ref{projective cover of 0} and Corollary~\ref{uniserial}, $P_0$ is uniserial of length two, with top $\operatorname{IC}_0$ and socle $\operatorname{IC}_1$. Applying $\mathbb{T}$ (Corollary~\ref{projective cover of n}), $P_1$ is uniserial of length two, with top $\operatorname{IC}_1$ and socle $\operatorname{IC}_0$. Hence
\[
[P_k:\operatorname{IC}_l]=1 \qquad \text{for all } k,l\in\{0,1\}.
\]
These multiplicities force the relations
\[
u_0v_0=0=v_0u_0.
\] It is important to note that there are no other relations which proves the base case.
Let $n\geq 2$ and assume $\operatorname{Perv}_{\operatorname{G}_{n-1}}(\operatorname{X}_{n-1},\Bbbk) \cong \text{rep}(\widehat{AA_{n-1}})$. 
The quiver associated to $\operatorname{Perv}_{\operatorname{G}_n}(\operatorname{X}_n,\Bbbk)_n$ is obtained by removing the $n^{\text{th}}$ vertex from the quiver associated to $\operatorname{Perv}_{\operatorname{G}_n}(\operatorname{X}_n,\Bbbk)$  but keeping the same relations i.e., 
\[\begin{tikzcd}
	0 && 1 && 2 && \cdots && {n-1}
	\arrow["{u_0}", shift left, from=1-1, to=1-3]
	\arrow["{v_0}", shift left, from=1-3, to=1-1]
	\arrow["{u_1}", shift left, from=1-3, to=1-5]
	\arrow["{v_1}", shift left, from=1-5, to=1-3]
	\arrow["{u_2}", shift left, from=1-5, to=1-7]
	\arrow["{v_2}", shift left, from=1-7, to=1-5]
	\arrow["{u_{n-2}}", shift left, from=1-7, to=1-9]
	\arrow["{v_{n-2}}", shift left, from=1-9, to=1-7].
\end{tikzcd}\]
The functor $F$ constructed in the Lemma \ref{embedding of category} is fully faithful and the categories $\operatorname{Perv}_{\operatorname{G}_n}(\operatorname{X}_n,\Bbbk)_n$ and $\operatorname{Perv}_{\operatorname{G}_{n-1}}(X_{n-1},\Bbbk)$ have the same quiver. Thus, we get 
$$\operatorname{Perv}_{\operatorname{G}_n}(\operatorname{X}_n,\Bbbk)_n \cong \operatorname{Perv}_{\operatorname{G}_{n-1}}(\operatorname{X}_{n-1},\Bbbk).$$
We get the relations $$u_iv_i=0=v_iu_i$$ for $0\leq i\leq n-2$ and no other relations amongst them. 

Using the Remark \ref{multiplicity one}, the multiplicity of $\operatorname{IC}_n$ in projective cover of $\operatorname{IC}_n$ is one and gives the relation $$u_{n-1}v_{n-1}=0.$$
Using \ref{bound on multiplicity} and the inductive step, the multiplicity of $\operatorname{IC}_{n-1}$ in its projective cover $P_{n-1}$ is bounded by the multiplicity of $\operatorname{IC}'_{n-1}$ in its projective cover $P'_{n-1}$ which is one. This forces the relation
$$v_{n-1}u_{n-1}=0.$$
Thus, the quiver of $\operatorname{Perv}_{\operatorname{G}_n}(\operatorname{X}_n,\Bbbk)$ has all the same relations as the quiver $\widehat{AA_n}$.

It remains to rule out further relations involving $u_{n-1}$ and $v_{n-1}$. From the above relations, it is clear that if one is staying on some path, one cannot make a U-turn.
Thus, the only possible non-zero paths which contain $u_{n-1}$ or $v_{n-1}$ are of the form 
$u_{n-1}u_{n-2}\cdots u_k =0$ and $v_kv_{k+1}\cdots v_{n-1} =0$. 
In either case, the multiplicity of $\operatorname{IC}_k$ in the projective cover of $\operatorname{IC}_n$ decreases to $0$ which contradicts the Remark \ref{multiplicity one}. Thus, $$u_iv_i=0=v_iu_i$$ for $0\leq i\leq n-1$ are all the relations in our quiver associated to $\operatorname{Perv}_{\operatorname{G}_n}(\operatorname{X}_n,\Bbbk)$. 
\end{proof}

\section{Applications}
The functor $\mathbb{T}$ takes the constant sheaf $\operatorname{IC}_{0}$ to the skyscraper sheaf $\operatorname{IC}_n$, but in general it is hard to compute $\mathbb{T}(\operatorname{IC}_k)$ for $0<k<n$.

Let $S^k$ be the simple representation in $\text{rep}(\widehat{AA_n})$ associated to $\operatorname{IC}_k$ in $\operatorname{Perv}_{\operatorname{G}_n}(\operatorname{X}_n,\Bbbk)$. Using our main result, we can try to describe indecomposable projective and injective objects from the quiver side. The projective cover of $S^n$ is uniserial with composition factors $S^0, S^{1},\allowbreak\dots, S^n$. This implies that the projective cover of $\operatorname{IC}_n$ i.e., $\mathbb{T}({}^p\operatorname{H}^0(j_{0!}\underline{\Bbbk}_{\operatorname{X}_n^{0}}\allowbreak[\dim \operatorname{X}_n^0]))$ is uniserial with composition factors $\operatorname{IC}_0,\allowbreak\operatorname{IC}_{1},\allowbreak\dots,\allowbreak\operatorname{IC}_{n}$.

From the Corollary \ref{uniserial}, the perverse sheaf $\mathbb{T}({}^p\operatorname{H}^0(j_{0!}\underline{\Bbbk}_{\operatorname{X}_n^{0}}[\dim \operatorname{X}_n^0]))$ is uniserial with composition factors $\mathbb{T}(\operatorname{IC}_{n}),  \ldots , \mathbb{T}(\operatorname{IC}_0)$. The projective cover being uniserial and matching the composition factors, we get $$\mathbb{T}(\operatorname{IC}_k) \cong \operatorname{IC}_{n-k}.$$

\begin{remark}\label{uniserial with T}
For $0 \leq k\leq n$, using the Corollary \ref{uniserial} the perverse sheaf $\mathbb{T}({}^p\operatorname{H}^0(j_{k*}\Bbbk\allowbreak[\dim \operatorname{X}_n^k]))$ is uniserial with composition factors $\operatorname{IC}_{n-k},\ldots, \operatorname{IC}_{0}$ and $\mathbb{T}({}^p\operatorname{H}^0(j_{k!}\Bbbk\allowbreak[\dim \operatorname{X}_n^k]))$ is uniserial with composition factors $\operatorname{IC}_{0},\ldots, \operatorname{IC}_{n-k}$.
\end{remark}

\subsection{Projective cover}
We can construct the projective cover of $\operatorname{IC}_k$ by understanding the properties of the projective cover from the quiver side. 
\begin{remark}\label{quiver multiplicity}
In $\widehat{AA_n}$, the multiplicity of each simple $S^l$ in the projective cover of $S^k$ is one.
The projective cover of $S^k$ is the following representation

\[\begin{tikzcd}
	\Bbbk & \Bbbk & \cdots & \Bbbk & \cdots & \Bbbk & \Bbbk
	\arrow["1"', from=1-2, to=1-1]
	\arrow["1"', from=1-3, to=1-2]
	\arrow["1"', from=1-4, to=1-3]
	\arrow["1", from=1-4, to=1-5]
	\arrow["1", from=1-5, to=1-6]
	\arrow["1", from=1-6, to=1-7]
\end{tikzcd}\] where the source is at vertex $k$.
\end{remark}

For $0\leq k \leq n$, let $$j_0^k : \bigsqcup_{i=0}^k \operatorname{X}_n^i \xhookrightarrow{} \operatorname{X}_n$$ be the open embedding of the union of the first $k+1$ strata and $$j_k : \operatorname{X}_n^k \xhookrightarrow{} \operatorname{X}_n$$ be the inclusion map of the stratum $\operatorname{X}_n^k$ in $\operatorname{X}_n$.

\begin{lemma}\label{simple kernel}
For $t<k$,
	\begin{align*}
	^p\operatorname{H}^0(j_{0!}^kj_0^{k*}\operatorname{IC}_t) & \cong \operatorname{IC}_t\\
	^p\operatorname{H}^0(j_{0*}^kj_0^{k*}\operatorname{IC}_t) & \cong \operatorname{IC}_t\\
	j_{0!*}^k(j_0^{k*}\operatorname{IC}_t) &\cong \operatorname{IC}_t.
	\end{align*}
\end{lemma}
\begin{proof}
Let $i_0^k:  \bigsqcup_{i=k+1}^n \operatorname{X}_n^i \xhookrightarrow{} \operatorname{X}_n$ be the closed embedding. Using the following distinguished triangle,
$$j_{0!}^kj_0^{k*} \operatorname{IC}_t \longrightarrow \operatorname{IC}_t \longrightarrow i_{0*}^ki_0^{k*}\operatorname{IC}_t,$$
we get the following long exact sequence 
$$
^p\operatorname{H}^{-1}(i_{0*}^ki_0^{k*}\operatorname{IC}_t) \longrightarrow {}^p\operatorname{H}^0(j_{0!}^kj_0^{k*} \operatorname{IC}_t) \rightarrow \operatorname{IC}_t \rightarrow {}^p\operatorname{H}^0(i_{0*}^ki_0^{k*}\operatorname{IC}_t) \rightarrow. 
$$
Using \ref{eq2} and $t$-exactness of $i_{0*}^k$, 
$$^p\operatorname{H}^l(i_{0*}^ki_0^{k*}\operatorname{IC}_t) = 0$$ for $l>-4$ which proves the first isomorphism. Applying Verdier duality to the first isomorphism, we get the second isomorphism.
Using \ref{eq2}, \ref{eq3}, and \cite[Lemma 3.3.34]{achar2021perverse} we get the third isomorphism.

\end{proof}

\begin{lemma}\label{Kernel}
Let $K$ be a perverse sheaf such that $K$ does not have $\operatorname{IC}_t$ for $t\geq k$ as a composition factor. Then, 
	$$^p\operatorname{H}^0(j_{0!}^kj_0^{k*}K) \cong j_{0!*}^k (j_0^{k*}K).$$
\end{lemma}
\begin{proof}
We will prove this using induction on the number of composition factors in $K$. 
Suppose $K$ is simple, i.e., $K\cong \operatorname{IC}_t$. Since $t<k$, we use the Lemma \ref{simple kernel}.

Suppose $K$ has $n$ composition factors. Then there exists an exact sequence
$$0\rightarrow \operatorname{IC}_t \rightarrow K \rightarrow K' \rightarrow 0$$ such that $K'$ has $n-1$ composition factors. Since $K$ does not have $\operatorname{IC}_l$ for $l\geq k$ as a composition factor, neither does $K'$. Thus, $^p\operatorname{H}^0(j_{0!}^kj_0^{k*}K') \cong j_{0!*}^k (j_0^{k*}K')$. Using \cite[Lemma 3.3.34]{achar2021perverse}, we prove our lemma.
\end{proof}

For $0\leq k\leq n$, consider the perverse sheaves $$\mathcal{P}_k :={}^p\operatorname{H}^0(j_{0!}^kj_{0}^{k*} (\mathbb{T}({}^p\operatorname{H}^0(j_{n-k!}\underline{\Bbbk}_{\operatorname{X}_n^{n-k}}[\dim \operatorname{X}_n^{n-k}])))).$$ The next lemma gives the multiplicity of $\operatorname{IC}_t$'s in $\mathcal{P}_k$'s.

\begin{lemma}\label{multiplicity of $P_k$}
For $0\leq k\leq n$ and $0\leq t\leq n$, the multiplicity of $\operatorname{IC}_t$ in $\mathcal{P}_k$ is one.
\end{lemma}
\begin{proof}
	
Let $K$ be the kernel of the map $\mathbb{T}({}^p\operatorname{H}^0(j_{n-k!}\underline{\Bbbk}_{\operatorname{X}_n^{n-k}}\allowbreak[\dim \operatorname{X}_n^{n-k}])) \to \mathbb{T}(\operatorname{IC}_{n-k})\cong\operatorname{IC}_k$.
Applying the right-exact functor $^p\operatorname{H}^0(j_{0!}^kj_{0}^{k*}(-))$ to the exact sequence 
$$0 \longrightarrow K\longrightarrow \mathbb{T}({}^p\operatorname{H}^0(j_{n-k!}\underline{\Bbbk}_{\operatorname{X}_n^{n-k}}[\dim \operatorname{X}_n^{n-k}])) \longrightarrow \operatorname{IC}_k \longrightarrow 0,$$ 
we get a long exact sequence
$$\longrightarrow {}^p\operatorname{H}^0(j_{0!}^kj_{0}^{k*}K)\longrightarrow \mathcal{P}_k \longrightarrow {}^p\operatorname{H}^0(j_{0!}^kj_{0}^{k*}\operatorname{IC}_k) \longrightarrow 0.$$

From the Corollary \ref{uniserial} and the Remark \ref{uniserial with T}, the kernel $K$ does not contain $\operatorname{IC}_t$ for $t\geq k$, and using the Lemma \ref{Kernel} we also get exactness on the left, i.e.,
$$0 \longrightarrow j_{0!*}^kj_{0}^{k*}K \longrightarrow \mathcal{P}_k \longrightarrow {}^p\operatorname{H}^0(j_{0!}^kj_{0}^{k*}\operatorname{IC}_k) \longrightarrow 0$$
is an exact sequence. 

Using the Remark \ref{uniserial with T}, the kernel $K$ has composition factors $\operatorname{IC}_t$ for $t<k$ with multiplicity one. Using the Lemma \ref{simple kernel}, we get that the multiplicity of $\operatorname{IC}_t$ in $j_{0!*}^kj_{0}^{k*}K$ for $t<k$ is one. 

Using the Corollary \ref{uniserial}, the object $$^p\operatorname{H}^0(j_{0!}^kj_{0}^{k*}\operatorname{IC}_k) \cong {}^p\operatorname{H}^0(j_{k!}\underline{\Bbbk}_{\operatorname{X}_n^{k}}[\dim \operatorname{X}_n^{k}])$$ has composition factors $\operatorname{IC}_t$ for $t\geq k$ with multiplicity one. Thus the multiplicity of $\operatorname{IC}_t$ for $0\leq t\leq n$ in $\mathcal{P}_k$ is one. 
\end{proof}

\begin{lemma}\label{unique simple quotient}
For $0\leq k\leq n$, the perverse sheaf $\mathcal{P}_k$ has a unique simple quotient $IC_k$. 
\end{lemma}
\begin{proof}
Observe that for $0\leq t\leq n$, we have
\begin{align*}
\operatorname{Hom}(\mathcal{P}_k , \operatorname{IC}_t) 
	&\cong \operatorname{Hom}( ^p\operatorname{H}^0(j_{0!}^kj_{0}^{k*} (\mathbb{T}({}^p\operatorname{H}^0(j_{n-k!}\underline{\Bbbk}_{\operatorname{X}_n^{n-k}}[\dim \operatorname{X}_n^{n-k}])))) , \operatorname{IC}_t)\\ 
	& \cong  \operatorname{Hom}(^p{\tau}^{\geq 0}(j_{0!}^kj_{0}^{k*} (\mathbb{T}({}^p\operatorname{H}^0(j_{n-k!}\underline{\Bbbk}_{\operatorname{X}_n^{n-k}}[\dim \operatorname{X}_n^{n-k}])))) , \operatorname{IC}_t) \\
	& \cong \operatorname{Hom}(j_{0!}^kj_{0}^{k*} (\mathbb{T}({}^p\operatorname{H}^0(j_{n-k!}\underline{\Bbbk}_{\operatorname{X}_n^{n-k}}[\dim \operatorname{X}_n^{n-k}]))) , \operatorname{IC}_t) \\
	& \cong \operatorname{Hom}( \mathbb{T}({}^p\operatorname{H}^0(j_{n-k!}\underline{\Bbbk}_{\operatorname{X}_n^{n-k}}[\dim \operatorname{X}_n^{n-k}])) , j_{0*}^{k}j_{0}^{k*}\operatorname{IC}_t)\\
	& \cong \operatorname{Hom}( \mathbb{T}({}^p\operatorname{H}^0(j_{n-k!}\underline{\Bbbk}_{\operatorname{X}_n^{n-k}}[\dim \operatorname{X}_n^{n-k}])) ,{}^p\operatorname{H}^0(j_{0*}^{k}j_{0}^{k*}\operatorname{IC}_t)).
\end{align*}
For $t>k$, we have 
$ j_{0!}^kj_{0}^{k*}\operatorname{IC}_t = 0$ which implies $$\operatorname{Hom}(\mathcal{P}_k , \operatorname{IC}_t)=0.$$ 

For $t<k$, we have $^p\operatorname{H}^0(j_{0*}^{k}j_{0}^{k*}\operatorname{IC}_t) \cong \operatorname{IC}_t$. 
Thus,
$$\operatorname{Hom}(\mathcal{P}_k , \operatorname{IC}_t) \cong \operatorname{Hom}( \mathbb{T}({}^p\operatorname{H}^0(j_{n-k!}\Bbbk[\dim \operatorname{X}_n^{n-k}])) ,\operatorname{IC}_t)=0$$
since $\mathbb{T}({}^p\operatorname{H}^0(j_{n-k!}\underline{\Bbbk}_{\operatorname{X}_n^{n-k}}[\dim \operatorname{X}_n^{n-k}]))$ has a unique simple quotient $\operatorname{IC}_{k}$.

For $t=k$, we have 
$$\operatorname{Hom}(\mathcal{P}_k , \operatorname{IC}_k) \cong \operatorname{Hom}(\mathbb{T}({}^p\operatorname{H}^0(j_{n-k!}\underline{\Bbbk}_{\operatorname{X}_n^{n-k}}[\dim \operatorname{X}_n^{n-k}])) ,{}^p\operatorname{H}^0(j_{k*}\underline{\Bbbk}_{\operatorname{X}_n^{k}}[\dim \operatorname{X}_n^{k}])).
$$
Using the Corollary \ref{uniserial} and the Remark \ref{uniserial with T}, $\mathbb{T}({}^p\operatorname{H}^0(j_{n-k!}\underline{\Bbbk}_{\operatorname{X}_n^{n-k}}\allowbreak[\dim \operatorname{X}_n^{n-k}]))$ has a unique simple quotient $\operatorname{IC}_{k}$ and $\operatorname{IC}_{k}$ is the unique simple subobject of ${}^p\operatorname{H}^0(j_{k*}\underline{\Bbbk}_{\operatorname{X}_n^{k}}\allowbreak[\dim \operatorname{X}_n^{k}])$. Since $\operatorname{IC}_{k}$ appears in both with multiplicity one, we get $\operatorname{Hom}(\mathcal{P}_k , \operatorname{IC}_k) = \Bbbk$.

\end{proof}

The following theorem proves $\mathcal{P}_k$ is the projective cover of $\operatorname{IC}_k$.
\begin{theorem}
For $0\leq k\leq n$, the perverse sheaf $\mathcal{P}_k$ is the projective cover of $\operatorname{IC}_k$ in $\operatorname{Perv}_{\operatorname{G}_n}(\operatorname{X}_n,\Bbbk)$.
\end{theorem}
\begin{proof}

Let $P_k$ be the projective cover of $\operatorname{IC}_k$ in $\operatorname{Perv}_{\operatorname{G}_n}(\operatorname{X}_n,\Bbbk)$. 
From the Lemma \ref{unique simple quotient}, the perverse sheaf $\mathcal{P}_k$ has a unique simple quotient $\operatorname{IC}_k$ which gives a surjective map from $P_k$ to $\mathcal{P}_k$.

\[\begin{tikzcd}
	{P_k} && {\mathcal{P}_k} \\
	\\
	&& {\operatorname{IC}_k}
	\arrow[dashed, two heads, from=1-1, to=1-3]
	\arrow[two heads, from=1-1, to=3-3]
	\arrow[two heads, from=1-3, to=3-3]
\end{tikzcd}\]

Using the Remark \ref{quiver multiplicity} and the Lemma \ref{multiplicity of $P_k$}, the multiplicity of simples matches in both perverse sheaves. The surjective map between perverse sheaves with the same composition factors is an isomorphism which proves our theorem.
\end{proof}

\bibliographystyle{amsalpha}
\bibliography{cite}

@book{achar2021perverse,
  title={Perverse sheaves and applications to representation theory},
  author={Achar, Pramod N},
  volume={258},
  year={2021},
  publisher={American Mathematical Soc.}
}

@book{assem2006elements,
  title={Elements of the representation theory of associative algebras: Volume 1: Techniques of representation theory},
  author={Assem, Ibrahim and Skowronski, Andrzej and Simson, Daniel},
  volume={65},
  year={2006},
  publisher={Cambridge University Press}
}

@book{beilinson2018faisceaux,
  title={Faisceaux pervers},
  author={Beilinson, Alexander and Bernstein, Joseph and Deligne, Pierre and Gabber, Ofer},
  volume={4},
  year={2018},
  publisher={Soci{\'e}t{\'e} math{\'e}matique de France Paris}
}

@article{MR1666554,
    AUTHOR = {Braden, Tom and Grinberg, Mikhail},
     TITLE = {Perverse sheaves on rank stratifications},
   JOURNAL = {Duke Math. J.},
  FJOURNAL = {Duke Mathematical Journal},
    VOLUME = {96},
      YEAR = {1999},
    NUMBER = {2},
     PAGES = {317--362},
      ISSN = {0012-7094,1547-7398},
   MRCLASS = {14F43 (32S60)},
  MRNUMBER = {1666554},
MRREVIEWER = {Abdellah\ Mokrane},
       DOI = {10.1215/S0012-7094-99-09609-6},
       URL = {https://doi-org.libezp.lib.lsu.edu/10.1215/S0012-7094-99-09609-6},
}

@article{cipriani2019perverse,
    AUTHOR = {Cipriani, Alessio and Woolf, Jon},
     TITLE = {When are there enough projective perverse sheaves?},
   JOURNAL = {Glasg. Math. J.},
  FJOURNAL = {Glasgow Mathematical Journal},
    VOLUME = {64},
      YEAR = {2022},
    NUMBER = {1},
     PAGES = {185--196},
      ISSN = {0017-0895,1469-509X},
   MRCLASS = {55N33 (18G80)},
  MRNUMBER = {4349392},
MRREVIEWER = {Wolfgang\ Rump},
       DOI = {10.1017/S0017089521000021},
       URL = {https://doi-org.libezp.lib.lsu.edu/10.1017/S0017089521000021},
}

@article{gelfand1996perverse,
    AUTHOR = {Gelfand, Sergei and MacPherson, Robert and Vilonen, Kari},
     TITLE = {Perverse sheaves and quivers},
   JOURNAL = {Duke Math. J.},
  FJOURNAL = {Duke Mathematical Journal},
    VOLUME = {83},
      YEAR = {1996},
    NUMBER = {3},
     PAGES = {621--643},
      ISSN = {0012-7094,1547-7398},
   MRCLASS = {14F32 (32S60)},
  MRNUMBER = {1390658},
MRREVIEWER = {Alexander\ E.\ Polishchuk},
       DOI = {10.1215/S0012-7094-96-08319-2},
       URL = {https://doi-org.libezp.lib.lsu.edu/10.1215/S0012-7094-96-08319-2},
}

@article{lőrincz2019categoriesequivariantdmodules,
    AUTHOR = {L{\H o}rincz, Andr\'as C. and Walther, Uli},
     TITLE = {On categories of equivariant {$\mathcal{D}$}-modules},
   JOURNAL = {Adv. Math.},
  FJOURNAL = {Advances in Mathematics},
    VOLUME = {351},
      YEAR = {2019},
     PAGES = {429--478},
      ISSN = {0001-8708,1090-2082},
   MRCLASS = {14F10 (14L30 14M27 16G20)},
  MRNUMBER = {3952575},
MRREVIEWER = {P.\ E.\ Newstead},
       DOI = {10.1016/j.aim.2019.04.051},
       URL = {https://doi-org.libezp.lib.lsu.edu/10.1016/j.aim.2019.04.051},
}

@book{milnor1974characteristic,
  title={Characteristic classes},
  author={Milnor, John Willard and Stasheff, James D},
  number={76},
  year={1974},
  publisher={Princeton university press}
}

@article{vilonen1994perverse,
    AUTHOR = {Vilonen, K.},
     TITLE = {Perverse sheaves and finite-dimensional algebras},
   JOURNAL = {Trans. Amer. Math. Soc.},
  FJOURNAL = {Transactions of the American Mathematical Society},
    VOLUME = {341},
      YEAR = {1994},
    NUMBER = {2},
     PAGES = {665--676},
      ISSN = {0002-9947,1088-6850},
   MRCLASS = {16D90 (18E99)},
  MRNUMBER = {1135104},
MRREVIEWER = {Jeremy\ Rickard},
       DOI = {10.2307/2154577},
       URL = {https://doi-org.libezp.lib.lsu.edu/10.2307/2154577},
}

\end{document}